\documentclass[11pt,reqno]{amsart}
\usepackage{amsmath,amsxtra,latexsym,amsthm,amssymb,amscd,pb-diagram}
\usepackage{mathrsfs,mathabx,amsfonts}
\usepackage[colorlinks=true,linkcolor=red,citecolor=blue]{hyperref}
\usepackage[margin=1in]{geometry}
\usepackage{bm}
\usepackage{color}
\usepackage{makecell,multirow,diagbox}
\usepackage{mathtools}
\usepackage[mathlines]{lineno}
\usepackage{verbatim} 
\usepackage{graphicx}
\usepackage{epsfig}
\usepackage{array}
\usepackage{enumitem}
\usepackage{silence}
\newtheorem{definition}{Definition}[section]
\newtheorem{theorem}{Theorem}[section]
\newtheorem{proposition}{Proposition}[section]
\newtheorem{lemma}{Lemma}[section]

\newtheorem{remark}{Remark}[section]
\newtheorem{example}{Example}[section]

\makeatletter
\def\@settitle{\begin{center}\Large\bfseries\@title\end{center}}
\makeatother

\begin{document} 
\title[Sharp-limsup threshold for semi-linear damped wave equations]{The sharp-limsup threshold for existence of global solutions to semi-linear damped wave equations with \texorpdfstring{$L^m$}{Lm}-based initial data}

\thanks{$^*$\textit{Corresponding author:} Tuan Anh Dao}

\maketitle
\centerline{\textbf{Duc An Phan}}
{\footnotesize
	\centerline{Department of Mathematics, Banking Academy of Vietnam}
	\centerline{12 Chua Boc, Kim Lien, Hanoi, Vietnam}
	\centerline{Email: anpd@hvnh.edu.vn}}
\medskip

\centerline{\textbf{Tuan Anh Dao}}
{\footnotesize
	\centerline{Faculty of Mathematics and Informatics, Hanoi University of Science and Technology}
	\centerline{No.1 Dai Co Viet road, Hanoi, Vietnam}
	\centerline{Email: anh.daotuan@hust.edu.vn}}

\begin{abstract}
In this paper, we are interested in the Cauchy problem for the semi-linear damped wave equation with the nonlinearity of critical type $\mathcal{N}_\mu(u):=|u|^p\mu(|u|)$ with $p>1$, where $\mu$ is a suitable modulus of continuity, under the assumption of additional $L^m$ regularity for initial data with $1<m\leq2$. Our main purpose is to determine a new condition on the modulus of continuity separating global existence for sufficiently small data if
$$
\limsup_{s\to0^+}\mu(s)/s^{p_m-p}< \infty
$$
and non-existence of global solutions for arbitrarily small data if
$$
\limsup_{s\to0^+}\mu(s)/s^{p_m-p}= \infty,
$$
where $p_m=1+(2m)/n$ stands for the so-called modified critical exponent. In other words, the sharp-limsup threshold is established in this work.
\end{abstract}

\tableofcontents

\section{Introduction}
In this work, we consider the following Cauchy problem for semi-linear damped wave equations with the nonlinearity of critical type:
\begin{equation}\label{eq:main}
\begin{cases}
u_{tt}-\Delta u+u_t=\mathcal{N}_\mu(u), &(t,x)\in(0,\infty)\times\mathbb{R}^n,\\
u(0,x)=u_0(x),\quad u_t(0,x)=u_1(x), &x\in\mathbb{R}^n,
\end{cases}
\end{equation}
where we assume that there exists $s_0>0$ fulfilling the condition
\begin{equation}\label{eq:germ-introduction}
\mathcal{N}_\mu(s)=|s|^p\mu(|s|)
\end{equation}
for $|s|\leq s_0$ and $1<p<p_m$. Here $p_m$ presents the so-called modified critical exponent of additional $L^m$ regularity for the initial data, i.e.
\begin{equation}\label{eq:Lm-critical-power-introduction}
p_m= p_{\rm crit}(m,n):= 1+\frac{2m}{n}\quad\text{ with } 1<m\leq2
\end{equation}
and $\mu$ is a local modulus of continuity. To get started, let us now recall several well-known results related to \eqref{eq:main}. Firstly, we can say that the classical semi-linear damped wave equation in the form
\begin{equation}\label{eq:power-model-introduction}
\begin{cases}
u_{tt}-\Delta u+u_t=|u|^p, &(t,x)\in(0,\infty)\times\mathbb{R}^n, \\
u(0,x)=u_0(x),\quad u_t(0,x)=u_1(x), &x\in\mathbb{R}^n,
\end{cases}
\end{equation}
where $p>1$, has been extensively investigated during the recent several decades. In the classical work \cite{Matsumura1976}, Matsumura studied nonlinear wave equations with dissipation and established basic decay estimates for solutions to the corresponding linear damped wave equation of \eqref{eq:power-model-introduction}, to which the diffusive structure of solutions was further investigated in \cite{Nishihara2003,Narazaki2004} and the references therein. In particular, the large-time behavior of the damped wave equation is closely related to that of the corresponding heat equation. Regarding the problem \eqref{eq:power-model-introduction} with the initial data having additional $L^1$ regularity, the Fujita exponent $p_{\rm Fuj}:=1+2/n$, coming from the semi-linear heat equation studied by Fujita \cite{Fujita1966}, serves as the critical exponent. Here, the critical exponent is understood as the threshold between the global existence of small-data solutions and the non-existence of global solutions even for small data. More precisely, the small-data global existence holds in the supercritical range $p>p_{\rm Fuj}$, whereas both the critical case $p>p_{\rm Fuj}$ and the subcritical case $p<p_{\rm Fuj}$ belong to the non-existence range of global solutions under suitable positivity assumptions for the initial data (see, for instance, \cite{TodorovaYordanov2001,IkehataOhta2002,Zhang2001}). Motivated by the critical case, Ebert-Girardi-Reissig \cite{EGR2020} considered the problem \eqref{eq:main} with the nonlinear term of power type $\mathcal{N}_\mu(u)=|u|^{p_{\rm Fuj}}\mu(|u|)$, where $\mu$ is an appropriate modulus of continuity. To be specific, they obtained a critical condition on $\mu$ which separates the global existence range from the non-existence range. More precisely, for $n=1,2$, a small data solution exists globally under the Dini condition
\begin{equation}\label{eq:dini-introduction}
\int_0^{c_0}\frac{\mu(s)}{s}ds<\infty\quad \text{ for a sufficiently small constant }c_0 >0.
\end{equation}
On the other hand, when \eqref{eq:dini-introduction} fails, they indicated a non-existence result for global solutions to claim their sharp threshold. As extending works of \cite{EGR2020}, Girardi \cite{Girardi2025} proved the global existence of small data solutions in $n=3$, more recently, Tang-Duong \cite{TangDuong2026} explored such result for $n=4$. From these observations, we can say that in the $L^1$ setting the critical behavior of the nonlinearity is characterized by \eqref{eq:dini-introduction}. \medskip

Concerning the additional $L^m$ regularity of the initial data with $1<m\leq2$, the situation is different. Ikehata-Ohta \cite{IkehataOhta2002} introduced the modified critical exponent $p_m$ defined in \eqref{eq:Lm-critical-power-introduction} by studying the global existence of small-data solutions in the supercritical case $p>p_m$ and the non-existence of global solutions even for small data in the subcritical case $1<p<p_m$ for the nonlinearity $|u|^{p-1}u$. Subsequently, Ikeda-Inui-Wakasugi \cite{IIW2017} extended the global existence results to higher dimensional cases by considering slowly decaying initial data in weighted Sobolev spaces. However, the critical case $p=p_m$ was not covered by their approach. Based on improved $L^p$-$L^q$ estimates for solutions to the corresponding linear damped wave equation, Ikeda-Inui-Okamoto-Wakasugi \cite{IIOW2019} proved the global existence of small-data mild solutions in both the supercritical case $p>p_m$ and the critical case $p=p_m$ under suitable assumptions on the parameters and the regularity of the initial data. Therefore, unlike the $L^1$ setting, the critical power $p=p_m$ belongs to the global existence range in the $L^m$ setting with $1<m\leq2$ under these assumptions. Regarding the critical regularity of nonlinearities, Girardi \cite[Remark 5.2]{Girardi2025} pointed out that, after replacing the $L^1$ assumption by $L^m$ integrability, the corresponding theory did not identify a necessary condition on the modulus or its dependence on the initial-data space. In particular, this question is stated explicitly in \cite[Example 5]{Girardi2025} for the one-dimensional classical damped wave equation at the critical power $p_{\rm crit}(m,1)= 1+2m$. Instead of treating this critical-power problem directly, we are interested in considering the subcritical range $1<p<p_m$ and measure the shift of nonlinear terms \eqref{eq:germ-introduction} with respect to the $L^m$-critical power. For this purpose, we set $\Lambda_\mu(s):=\mu(s)/s^{p_m-p}$, that is, $|s|^p\mu(|s|)=|s|^{p_m}\Lambda_\mu(|s|)$ for $s\in (0,s_0]$. This means that $\Lambda_\mu(s)$ describes how $|s|^p\mu(|s|)$ compares with the $L^m$-critical power $|s|^{p_m}$ as $s\to0^+$. More precisely, we want to distinguish the following two cases:
\begin{equation}\label{eq:limsup-introduction}
\limsup_{s\to0^+}\Lambda_\mu(s)<\infty \quad \text{ and } \quad \limsup_{s\to0^+}\Lambda_\mu(s)=\infty.
\end{equation}

Our first main goal in this paper is to establish the global existence of small-data solutions under the first condition in \eqref{eq:limsup-introduction} together with $1\leq n\leq4$, $1<m\leq2$, $1<p<p_m$ and Assumption \ref{M1}. We are going to prove that for sufficiently small data in the space $\mathcal{D}^{\alpha}_{m}$ defined in \eqref{eq:data-space}, there exists a unique global mild solution to \eqref{eq:main}. Moreover, the global obtained solution satisfies the decay estimates corresponding to the $L^m$-critical problem. Among other things, one realizes that the restriction for dimensions $1\leq n\leq4$ comes from in the treatment of the high-frequency estimates. Next, we devote the second main objective to the second condition in \eqref{eq:limsup-introduction}. By assuming the additional assumption \ref{M2}, we want to show that for any $n\geq1$ and any $\varepsilon>0$, there exist non-negative initial data $u_0,u_1\in\mathcal{C}_0^\infty$ with $\left\lVert(u_0,u_1)\right\rVert_{\mathcal{D}^{\alpha}_{m}} \leq\varepsilon$ under which the problem \eqref{eq:main} has no global energy solution. We also construct fixed non-negative profiles $f,g\notin L^1$ with $(f,g)\in\mathcal{D}^{\alpha}_{m}$ such that the same non-existence conclusion still holds for the initial data $\varepsilon(f,g)$ for any $0<\varepsilon\leq1$. In other words, we prove non-existence for arbitrarily small compactly supported data and for any sufficiently small multiple of a suitable fixed pair of non-negative initial profiles in the infinite-limsup case. For this reason, under the restriction of $1\leq n\leq4$ and Assumptions \ref{M1}-\ref{M2}, the two alternatives in \eqref{eq:limsup-introduction} give a sharp dichotomy in this paper between global existence for all sufficiently small data and non-existence of global energy solutions for arbitrarily small data. \medskip

\noindent\textbf{Notations:} Throughout the paper, we write $f\lesssim g$ if there exists a constant $C>0$ such that $f\leq Cg$, and $f\sim g$ if both $f\lesssim g$ and $g\lesssim f$ hold. We also denote $\mathbb{N}_0=\{0,1,2,\ldots\}$. For $1<q<\infty$ and $s\in\mathbb{R}$, $H_q^s$ presents the Bessel-potential space with norm
$$
\left\lVert f\right\rVert_{H_q^s}:=\left\lVert \langle\nabla\rangle^s f\right\rVert_{L^q} \quad\text{ where } \langle\nabla\rangle^s=\mathcal{F}^{-1}\langle\xi\rangle^s\mathcal{F}, \quad \langle\xi\rangle=\sqrt{1+|\xi|^2}.
$$
When $s\geq0$, $\dot{H}_q^s$ stands for the homogeneous space with seminorm $\left\lVert |\nabla|^s f\right\rVert_{L^q}$. In particular, we write $H^s=H_2^s$ and $\dot{H}^s=\dot{H}_2^s$. For convenience later, we use the following quantities:
\begin{equation*}\label{eq:sym-definition}
\alpha:=\max\left\{m,\frac{2(n-1)}{n+1}\right\},\quad \beta_q=(n-1)\left|\frac{1}{2}-\frac{1}{q}\right|, \quad p_m=1+\frac{2m}{n},\quad \delta=p_m-p
\end{equation*}
with $n\geq1$, $1<m\leq2$ and $1<q<\infty$. Finally, we define the initial data space by
\begin{equation} \label{eq:data-space}
\mathcal{D}^{\alpha}_{m}:= \bigl(H^2\cap H_3^2\cap H_{\alpha}^{\beta_{\alpha}}\cap L^m\bigr) \times\bigl(H^1\cap H_3^1\cap L^m\bigr).
\end{equation}

\noindent \textbf{This paper is organized as follows:} In Section \ref{sec:prelim}, we introduce the assumptions and the data space, construct the global continuation of the nonlinearity and state the main results. In addition, we give some examples of admissible moduli and compare the present threshold with the $L^1$-Dini condition. Subsequently, we prove the global existence result in Section \ref{sec:global}. Finally, in Section \ref{sec:blowup} we prove the non-existence result.

\section{Main results}\label{sec:prelim}
\subsection{Preliminaries}

\begin{definition}
For $s_0>0$, a function $\mu:[0,s_0]\to[0,\infty)$ is called a local modulus of continuity if it is continuous, non-decreasing and concave such that $\mu(0)=0$ and $\mu(s)>0$ for $s\in(0,s_0]$.
\end{definition}

\noindent\textbf{Assumptions:} For $s_0>0$, we assume that $\mu$ satisfies the following conditions:
\begin{enumerate}[label=\textbf{(M\arabic*)}, ref=\textbf{(M\arabic*)}]
\item \label{M1} $\mu$ is a local modulus of continuity and $\mu\in \mathcal{C}^1((0,s_0])$.
\item\label{M2} The function $h_0:[0,s_0]\to[0,\infty)$ defined by $h_0(s):=s^p\mu(s)$ is convex.
\end{enumerate}
By \ref{M1}, the concavity of $\mu$ gives $\mu(0)\leq\mu(s)-s\mu'(s)$ for $0<s\leq s_0$. Since $\mu(0)=0$ and $\mu$ is non-decreasing, we obtain
\begin{equation}\label{eq:modulus-derivative}
0\leq s\mu'(s)\leq\mu(s), \quad 0<s\leq s_0.
\end{equation}

\begin{lemma}[\textbf{A construction of the function $h$}]\label{lem:extension}
Assume that \ref{M1} holds. There exists a non-decreasing function $h\in\mathcal{C}^1([0,\infty))$ such that $h=h_0$ on $[0,s_0]$ and the following estimates are satisfied:
\begin{align}
{\rm i)}\quad & 0\leq h(s)\lesssim s^p, \quad 0\leq h'(s)\lesssim s^{p-1} \quad \text{ for any } s\geq0, \label{eq:p-growth-global} \\
{\rm ii)}\quad & h(s)\geq cs^p \quad \text{ for some } c>0 \text{ and any sufficiently large } s. \label{eq:h-large-growth}
\end{align} 
Moreover, if we set $\mathcal{N}_\mu(s):=h(|s|)$ for $s\in\mathbb{R}$, then $\mathcal{N}_\mu\in\mathcal{C}^1(\mathbb{R})$. In particular, if \ref{M2} holds, then both $h$ and $\mathcal{N}_\mu$ are convex.
\end{lemma}
\begin{proof}
It is clear to see that
$$
h_0'(s)=ps^{p-1}\mu(s)+s^p\mu'(s).
$$
Using \eqref{eq:modulus-derivative} and the boundedness of $\mu$, we obtain
\begin{equation}\label{eq:local-p-bounds}
|h_0^{(j)}(s)| \lesssim s^{p-j}, \quad j=0,1 \text{ and } 0<s\leq s_0.
\end{equation}
By \eqref{eq:modulus-derivative}, we deduce that $h_0$ is non-decreasing on $[0,s_0]$. Moreover, using \eqref{eq:local-p-bounds} together with $p>1$, we get
$$
\frac{h_0(s)-h_0(0)}{s}=s^{p-1}\mu(s)\to 0 \text{ as } s\to0^+, \quad\text{ i.e. } \quad h_0'(0)=0.
$$
Combining this with $h_0'(s)\to0$ as $s\to0^+$ due to \eqref{eq:local-p-bounds}, we obtain $h_0\in\mathcal{C}^1([0,s_0])$. We choose a non-decreasing function $\vartheta\in\mathcal{C}^\infty([s_0,2s_0])$ satisfying
$$
0\leq\vartheta\leq1, \quad \vartheta(s_0)=0,\quad \vartheta(2s_0)=1,\quad \vartheta'(s_0)=\vartheta'(2s_0)=0.
$$
We choose $C_*>0$ so that $C_*ps^{p-1}\geq h_0'(s_0)$ on $[s_0,2s_0]$ and introduce
$$
g(s):=
\begin{cases}
(1-\vartheta(s))h_0'(s_0)+\vartheta(s)C_*ps^{p-1} &\text{ if  } s_0\leq s\leq2s_0,\\
C_*ps^{p-1} &\text{ if } s\geq2s_0.
\end{cases}
$$
One observes that $g\in\mathcal{C}^1([s_0,\infty))$ and
$$
g'(s)=
\begin{cases}
\vartheta'(s)\bigl(C_*ps^{p-1}-h_0'(s_0)\bigr)+\vartheta(s)C_*p(p-1)s^{p-2} &\text{ if } s_0<s<2s_0,\\
C_*p(p-1)s^{p-2} &\text{ if } s>2s_0,
\end{cases}
$$
which gives $g'\geq0$. We define
$$
h(s):=
\begin{cases}
h_0(s) &\text{ if } 0\leq s\leq s_0, \\
h_0(s_0)+\displaystyle\int_{s_0}^s g(r)dr &\text{ if }  s\geq s_0.
\end{cases}
$$
By $g(s_0)=h_0'(s_0)$, one claims that $h\in\mathcal{C}^1([0,\infty))$ and
$$
0 \leq h'(s)=
\begin{cases}
h_0'(s) & \text{ if } 0\leq s\leq s_0,\\
g(s) & \text{ if } s>s_0.
\end{cases}
$$
On $(s_0,2s_0)$, we have $h'=g$. Since $h$ and $g$ are bounded on $[s_0,2s_0]$ and $s^{p-j}\sim s_0^{p-j}$, we get
\begin{equation} \label{eq:h-middle-bounds}
|h^{(j)}(s)|\lesssim s^{p-j},\quad j=0,1,\quad s_0<s<2s_0.
\end{equation}
From \eqref{eq:local-p-bounds}, \eqref{eq:h-middle-bounds}, and the identity $h(s)=h(2s_0)+C_*\bigl(s^p-(2s_0)^p\bigr)$ for $s\geq2s_0$, we obtain \eqref{eq:p-growth-global}. Moreover, $\displaystyle\lim_{s\to\infty} h(s)/s^p=C_*>0$ gives \eqref{eq:h-large-growth} with $c=C_*/2$. \medskip

For $s\neq0$, we notice that
$$
\mathcal{N}_\mu'(s)=
\begin{cases}
h'(s) & \text{ if } s>0,\\
-h'(-s) & \text{ if } s<0.
\end{cases}
$$
By \eqref{eq:p-growth-global}, for $s\neq0$ we obtain
$$
\left|\frac{\mathcal{N}_\mu(s)-\mathcal{N}_\mu(0)}{s}\right|=\frac{h(|s|)}{|s|}\lesssim |s|^{p-1} \quad \text{ and } \quad |\mathcal{N}_\mu'(s)|\lesssim |s|^{p-1}.
$$
Since $p>1$, the first estimate gives $\mathcal{N}_\mu'(0)=0$, while the second one implies that $\mathcal{N}_\mu'(s)\to0$ as $s\to0$. Hence, we obtain $\mathcal{N}_\mu\in\mathcal{C}^1(\mathbb{R})$. Assume now that \ref{M2} holds. It is obvious to see that $h_0'$ is non-decreasing on $[0,s_0]$ due to the convexity of $h_0$. Since $g'\geq0$ on $[s_0,\infty)$ and $g(s_0)=h_0'(s_0)$, we deduce that $h'$ is non-decreasing on $[0,\infty)$, i.e. $h$ is convex. For $s,t\in\mathbb{R}$ and $\lambda\in[0,1]$, the monotonicity and convexity of $h$ give
$$
\mathcal{N}_\mu(\lambda s+(1-\lambda)t)\leq h\bigl(\lambda|s|+(1-\lambda)|t|\bigr)\leq \lambda \mathcal{N}_\mu(s)+(1-\lambda)\mathcal{N}_\mu(t).
$$
Thus, it follows that $\mathcal{N}_\mu$ is convex on $\mathbb{R}$. This completes our proof.
\end{proof}
Concerning the existence and non-existence results, we will use the following solution classes.

\begin{definition}[Mild solution]\label{def:mild}
Let $T\in(0,\infty]$ and let $D(t)$ be the linear solution operator given by \eqref{eq:D-fourier}. A function $u\in L^\infty_{\mathrm{loc}}([0,T);L^2)$ is a mild solution to \eqref{eq:main} on $[0,T)$ if the integral below is well-defined in $L^2$ and the relation
$$
u(t)=D(t)(u_0+u_1)+\partial_tD(t)u_0+\int_0^tD(t-\tau)\mathcal{N}_\mu(u(\tau))d\tau
$$
holds in $L^2$ for a.e. $t\in[0,T)$.
\end{definition}
Following \cite[Section 2]{IkedaWakasugi2015} and \cite[Definition 2.1]{ChenReissig2024}, we introduce the following notion of energy solutions.

\begin{definition}[Energy solution]\label{def:energy}
Let $T\in(0,\infty]$ and $(u_0,u_1)\in H^1\times L^2$. A function $u\in\mathcal{C}([0,T);H^1) \cap\mathcal{C}^1([0,T);L^2)$ is called an energy solution to \eqref{eq:main} on $[0,T)$ if $u(0)=u_0$, $u_t(0)=u_1$, $\mathcal{N}_\mu(u)\in L^1_{\mathrm{loc}}((0,T)\times\mathbb{R}^n)$ and
\begin{equation} \label{eq:energy-formulation}
\int_0^T\int_{\mathbb{R}^n} u\bigl(\varphi_{tt}-\Delta\varphi-\varphi_t\bigr) dx dt =\int_0^T\int_{\mathbb{R}^n} \mathcal{N}_\mu(u)\varphi dx dt
\end{equation}
for any $\varphi\in\mathcal{C}_0^\infty((0,T)\times\mathbb{R}^n)$.
\end{definition}

\begin{remark}
{\rm
The equivalence between mild solutions in sense of Definition \ref{def:mild} and energy solutions in sense of Definition \ref{def:energy} is verified in Lemma \ref{lem:mild-energy}.
}
\end{remark}

\subsection{Main results}
Let us consider the finite-limsup condition and infinite-limsup condition to state the global existence and non-existence results, respectively.

\begin{theorem}[Global existence of small-data solutions] \label{thm:global}
Let $1\leq n\leq4$, $1<m\leq2$, $1<p<p_m$ and $(u_0,u_1)\in\mathcal{D}^{\alpha}_{m}$. Assume that the modulus of continuity satisfies \ref{M1} and
\begin{equation}\label{eq:finite-limsup}
\limsup_{s\to0^+}\Lambda_\mu(s)<\infty.
\end{equation}
Then, there exists $\varepsilon_0>0$ such that whenever $\left\lVert (u_0,u_1)\right\rVert_{\mathcal{D}^{\alpha}_{m}}\leq\varepsilon_0$, the problem \eqref{eq:main} admits a unique global mild solution in the class
$$u\in \mathcal{C}([0,\infty);H^2\cap L^{\alpha}) \cap \mathcal{C}^1([0,\infty);H^1)  \cap L^\infty_{\mathrm{loc}}([0,\infty);L^\infty). $$
Furthermore, the following estimates for any $t\geq0$ hold:
\begin{align*}
\left\lVert u(t)\right\rVert_{\dot{H}^2}\lesssim& (1+t)^{-\frac{n}{2}(\frac{1}{m}-\frac{1}{2})-1}\left\lVert (u_0,u_1)\right\rVert_{\mathcal{D}^{\alpha}_{m}},\\
\left\lVert u(t)\right\rVert_{L^{\alpha}}\lesssim& (1+t)^{-\frac{n}{2}(\frac{1}{m}-\frac{1}{\alpha})}\left\lVert (u_0,u_1)\right\rVert_{\mathcal{D}^{\alpha}_{m}}, \label{eq:global-alpha} \\
\left\lVert u(t)\right\rVert_{L^\infty}\lesssim& (1+t)^{-\frac{n}{2m}}\left\lVert (u_0,u_1)\right\rVert_{\mathcal{D}^{\alpha}_{m}}.
\end{align*}
\end{theorem}

\begin{theorem}[Non-existence of global solutions for arbitrarily small data] \label{thm:blowup}
Let $n\geq1$, $1<m\leq2$ and $1<p<p_m$. Assume that the modulus of continuity satisfies \ref{M1}-\ref{M2} and
\begin{equation}\label{eq:infinite-limsup}
\limsup_{s\to0^+}\Lambda_\mu(s)=\infty.
\end{equation}
Then, for any $\varepsilon>0$ there exist non-negative functions $u_0,u_1\in\mathcal{C}_0^\infty$ with $\left\lVert (u_0,u_1)\right\rVert_{\mathcal{D}^{\alpha}_{m}}\leq\varepsilon$ such that the problem \eqref{eq:main} has no global energy solution. Moreover, there exist fixed non-negative functions $f,g\in\mathcal{C}^\infty\setminus L^1$ such that $(f,g)\in\mathcal{D}^{\alpha}_{m}$, $\left\lVert(f,g)\right\rVert_{\mathcal{D}^{\alpha}_{m}}\leq1$, and the problem \eqref{eq:main} with initial data $u_0(x)=\varepsilon f(x)$, $u_1(x)=\varepsilon g(x)$ has no global energy solution for any $0<\varepsilon\leq1$.
\end{theorem}

\begin{remark}
{\rm
Under \ref{M1}-\ref{M2}, the global existence result in Theorem \ref{thm:global} holds for $1\leq n\leq4$, whereas the non-existence result in Theorem \ref{thm:blowup} holds for any $n\geq1$. Hence, the conditions \eqref{eq:finite-limsup} and \eqref{eq:infinite-limsup} provide a sharp limsup threshold between small-data global existence and non-existence of global energy solutions for arbitrarily small data when $1\leq n\leq4$.

The restriction $1\leq n\leq4$ in Theorem \ref{thm:global} comes from the treatment of the high-frequency part in the $L^\infty$ estimates. More precisely, to apply the Sobolev embedding $H_3^d\hookrightarrow L^\infty$, we need to choose a regularity parameter $d>n/3$. On the other hand, due to the regularity of the initial data, we require $d+\beta_3\leq2$. Since $\beta_3=(n-1)/6$, these two conditions require $n/3+(n-1)/6<2$, which holds only for $1\leq n\leq4$. Whether the finite-limsup condition \eqref{eq:finite-limsup} still ensures the global existence of small-data solutions in higher dimensions under suitable regularity assumptions remains an open question.
}
\end{remark}

We give some examples of admissible moduli for these limsup cases and compare the present $L^m$ setting with the $L^1$ critical-modulus problem.

\begin{example}
{\rm
Let $\mu(s)=s^\gamma$ on $[0,s_0]$, where $0<\gamma\leq1$. Then, the assumptions \ref{M1} and \ref{M2} holds. One recognizes
$$
\limsup_{s\to0^+}\Lambda_\mu(s)= \limsup_{s\to0^+}s^{\gamma-\delta}=
\begin{cases}
0 & \text{ if } \gamma>\delta,\\
1 & \text{ if } \gamma=\delta,\\
\infty & \text{ if } \gamma<\delta.
\end{cases}
$$
Thus, Theorem \ref{thm:global} applies for $\gamma\geq\delta$ and $1\leq n\leq4$. For $\gamma<\delta$, Theorem \ref{thm:blowup} applies for any $n\geq1$. Moreover, If $\gamma=\delta$, then $\mathcal{N}_\mu(s)=|s|^{p_m}$ for $|s|\leq s_0$ which comes back to the usual power nonlinearity with the critical exponent.
}
\end{example}

\begin{example}\label{Example-2.2}
{\rm
Let fix $\delta\in (0,1)$. For $\gamma\in\mathbb{R}$, we define
$$
\mu(0)=0,\quad \mu(s)=s^\delta\bigl(\log(e/s)\bigr)^\gamma \quad\text{ with } 0<s\leq s_0,
$$
where $s_0>0$ is sufficiently small for each fixed $\gamma$. It is obvious to see that
\begin{align}
\frac{s\mu'(s)}{\mu(s)} =& \delta-\frac{\gamma}{\log(e/s)}, \notag\\
\frac{s^2\mu''(s)}{\mu(s)} =& \delta(\delta-1)-\frac{\gamma(2\delta-1)}{\log(e/s)}+\frac{\gamma(\gamma-1)}{\bigl(\log(e/s)\bigr)^2}. \label{eq:log-modulus-second-derivative}
\end{align}
Since $0<\delta<1$ and $\log(e/s)\to\infty$ as $s\to0^+$, for sufficiently small $s_0$ we have $\mu'(s)>0$ and $\mu''(s)<0$ on $(0,s_0]$. Together with $\mu(s)\to 0= \mu(0)$ as $s\to0^+$, we can see that the assumption \ref{M1} holds. For $h_0(s)=s^p\mu(s)$, taking account of $p+\delta=p_m$, we obtain
$$
\begin{aligned}
\frac{s^2h_0''(s)}{h_0(s)}=p_m(p_m-1)-\frac{\gamma(2p_m-1)}{\log(e/s)}+\frac{\gamma(\gamma-1)}{\bigl(\log(e/s)\bigr)^2} \to p_m(p_m-1)>0 \quad \text{ as } s\to0^+.
\end{aligned}
$$
For sufficiently small $s_0$, we have $h_0''(s)>0$ for $0<s\leq s_0$. Due to the fact that $h_0$ is continuous at $0$, it follows \ref{M2}. Moreover, one finds
$$
\limsup_{s\to0^+}\Lambda_{\mu}(s)= \limsup_{s\to0^+}\bigl(\log(e/s)\bigr)^\gamma =
\begin{cases}
0 & \text{ if } \gamma<0,\\
1 & \text{ if } \gamma=0,\\
\infty & \text{ if } \gamma>0.
\end{cases}
$$
Hence, for $\gamma\leq0$ and $1\leq n\leq4$, we may apply Theorem \ref{thm:global}. For $\gamma>0$, Theorem \ref{thm:blowup} applies for any $n\geq1$.
}
\end{example}

\begin{example}
{\rm
For $\gamma\geq0$, we define
$$
\mu(0)=0, \quad \mu(s)=s\bigl(\log(e/s)\bigr)^\gamma\quad\text{ with } 0<s\leq s_0,
$$
where $s_0>0$ is sufficiently small for each fixed $\gamma$. Let us now take $n\in\{1,2,3\}$ and $\max\{1,n/2\}<m\leq2$, then $p=2m/n>1$. Thus, we have
$$
\frac{s\mu'(s)}{\mu(s)}=1-\frac{\gamma}{\log(e/s)}, \quad \frac{s^2\mu''(s)}{\mu(s)}=\frac{\gamma}{\log(e/s)}\left(-1+\frac{\gamma-1}{\log(e/s)}\right).
$$
Following the same arguments as we did in Example \ref{Example-2.2}, we may conclude that the two assumptions \ref{M1} and \ref{M2} are satisfied. In addition, it is clear to see that
$$
\limsup_{s\to0^+}\Lambda_{\mu}(s)= \limsup_{s\to0^+}\bigl(\log(e/s)\bigr)^\gamma= 
\begin{cases}
1 & \text{ if } \gamma=0,\\
\infty & \text{ if } \gamma>0.
\end{cases}
$$
Thus, we can apply Theorem \ref{thm:global} for $\gamma=0$ and Theorem \ref{thm:blowup} for $\gamma>0$.
}
\end{example}

\section{Existence part of global solutions}\label{sec:global}
\subsection{Useful estimates}
First, we define the solution operator $D(t)$ to the corresponding linear equation of \eqref{eq:main} by
\begin{equation}\label{eq:D-fourier}
\widehat{D(t)f}(\xi)=\mathrm{e}^{-t/2}\mathcal{L}(t,\xi)\widehat{f}(\xi),
\end{equation}
where
\begin{equation}\label{eq:L-formula}
\mathcal{L}(t,\xi)=
\begin{cases}
\dfrac{\sinh\bigl(t\sqrt{1/4-|\xi|^2}\bigr)}{\sqrt{1/4-|\xi|^2}} &\text{ if } |\xi|< 1/2,\\
t &\text{ if } |\xi|= 1/2,\\
\dfrac{\sin\bigl(t\sqrt{|\xi|^2-1/4}\bigr)}{\sqrt{|\xi|^2-1/4}} &\text{ if } |\xi|> 1/2.
\end{cases}
\end{equation}
We can write the solution to the corresponding linear equation of \eqref{eq:main} as follows:
\begin{equation}\label{eq:linear-solution}
u^{\mathrm{lin}}(t)=D(t)(u_0+u_1)+\partial_tD(t)u_0.
\end{equation}
By Duhamel's principle, the mild solution to \eqref{eq:main} is given by
\begin{equation}\label{eq:duhamel-formula}
u(t)=u^{\mathrm{lin}}(t)+\mathcal{G}[u](t) \quad \text{ where } \mathcal{G}[u](t):=\int_0^tD(t-\tau)\mathcal{N}_\mu(u(\tau))d\tau.
\end{equation}
For the frequency decomposition, let $0<\varepsilon_L<1/4$ and take a radial function $\chi_L\in\mathcal{C}_0^\infty$ satisfying
$$
0\leq\chi_L\leq1, \quad \chi_L(\xi)=1 \text{ for } |\xi|\leq\varepsilon_L, \quad \chi_L(\xi)=0 \text{ for } |\xi|\geq2\varepsilon_L.
$$
We denote by $\chi_L(\nabla)$, the corresponding Fourier multiplier and set $\chi_H(\nabla):=I-\chi_L(\nabla)$. Thus, $\chi_H(\xi)=1-\chi_L(\xi)$ vanishes for small $|\xi|$. Since the symbol $|\xi|^d\langle\xi\rangle^{-d}\chi_H(\xi)$ satisfies the Mikhlin multiplier condition for $d\geq0$, by \cite[Theorem 6.2.7]{Grafakos2014} we achieve
\begin{equation}\label{eq:high-frequency-sobolev}
\left\lVert |\nabla|^d\chi_H(\nabla)f\right\rVert_{H_q^s} \lesssim \left\lVert f\right\rVert_{H_q^{s+d}}, \quad 1<q<\infty, \quad s\in\mathbb{R}, \quad d\geq0.
\end{equation}
Then, we obtain the following estimates from \cite[Theorem 1.1]{IIOW2019} and \cite[Lemma 2.1]{TangDuong2026}.
\begin{lemma} \label{lem:linear-general}
Let $n\geq1$, $j\in\{0,1\}$ and $s_1\geq s_2\geq0$. If $1\leq r\leq q<\infty$ with $q>1$, then it holds
\begin{equation}
\left\lVert \partial_t^j|\nabla|^{s_1}D(t)f\right\rVert_{L^q}\lesssim (1+t)^{-\frac {n}{2}(\frac{1}{r}-\frac{1}{q})-\frac{s_1-s_2}{2}-j} \left\lVert |\nabla|^{s_2}\chi_L(\nabla)f\right\rVert_{L^r}+\mathrm{e}^{-ct}\left\lVert |\nabla|^{s_1}\chi_H(\nabla)f\right\rVert_{H_q^{\beta_q+j-1}}. \label{eq:linear-Lq}
\end{equation}
If $1\leq r\leq\infty$, $1<q<\infty$ and $d>n/q$, then it holds
\begin{equation}
\left\lVert \partial_t^j|\nabla|^{s_1}D(t)f\right\rVert_{L^\infty}\lesssim (1+t)^{-\frac {n}{2r}-\frac{s_1-s_2}{2}-j} \left\lVert |\nabla|^{s_2}\chi_L(\nabla)f\right\rVert_{L^r}+\mathrm{e}^{-ct}\left\lVert |\nabla|^{s_1+d}\chi_H(\nabla)f\right\rVert_{H_q^{\beta_q+j-1}}. \label{eq:linear-infty}
\end{equation}
\end{lemma}

\begin{proposition}[Fractional Gagliardo-Nirenberg inequality, \cite{HMOZ2011}]\label{prop:GN}
Let $1<q,q_0,q_1<\infty$, $a>0$, and $0\leq s<a$. If there exists $\omega\in[s/a,1]$ such that
$$
\frac{1}{q}-\frac{s}{n}=\frac{1-\omega}{q_0}+\omega\left(\frac{1}{q_1}-\frac{a}{n}\right),
$$
then it holds
$$
\left\lVert f\right\rVert_{\dot{H}_q^s} \lesssim \left\lVert f\right\rVert_{L^{q_0}}^{1-\omega} \left\lVert f\right\rVert_{\dot{H}_{q_1}^a}^{\omega}.
$$
\end{proposition}

\subsection{Proof of Theorem \ref{thm:global}}
At first, we have $m\leq\alpha\leq2$ and
$$
\alpha\leq\max\left\{m,\frac{6}{5}\right\}\leq1+\frac{m}{2}\leq p_m
$$
by $1\leq n\leq4$ and $1<m\leq2$. Since $\alpha\geq2(n-1)/(n+1)$, it also holds $0\leq\beta_\alpha \le 1$. For $T>0$, we set
$$
X(T)= \big\{u:[0,T]\times\mathbb{R}^n\to\mathbb{R} \text{ such that } u(t)\in L^\alpha\cap\dot{H}^2\cap L^\infty \text{ for a.e. } t\in[0,T] \text{ and } \left\lVert u\right\rVert_{X(T)} <\infty\big\},
$$
where
\begin{align}
\left\lVert u\right\rVert_{X(T)}:=\operatorname*{ess\,sup}_{0\leq t\leq T}\Big\{&(1+t)^{\frac{n}{2}(\frac{1}{m}-\frac{1}{\alpha})}\left\lVert u(t)\right\rVert_{L^{\alpha}} \notag\\
&+(1+t)^{\frac{n}{2}(\frac{1}{m}-\frac{1}{2})+1}\left\lVert u(t)\right\rVert_{\dot{H}^2}+(1+t)^{\frac {n}{2m}}\left\lVert u(t)\right\rVert_{L^\infty}\Big\}. \label{eq:X-norm}
\end{align}
The notation $X(\infty)$ is defined by replacing $[0,T]$ with $[0,\infty)$ in \eqref{eq:X-norm}. Moreover, we set
$$
Y(T):=L^\infty([0,T];L^2) \quad \text{ with the norm } \left\lVert u\right\rVert_{Y(T)}:=\operatorname*{ess\,sup}_{0\leq t\leq T}\left\lVert u(t)\right\rVert_{L^2}
$$
and for $K>0$, we introduce
$$
X(T,K):=\{u\in X(T):\left\lVert u\right\rVert_{X(T)}\leq K\}.
$$
Following the idea of the proof of \cite[Lemma A.1]{IIOW2019}, we establish the following lemma.
\begin{lemma}\label{lem:closed}
For any finite $T>0$ and $K>0$, the set $X(T,K)$ is a closed subset of $Y(T)$.
\end{lemma}

\begin{proof}
We first verify $X(T)\subset Y(T)$. Since $1<\alpha\leq2$, by interpolation between $L^\alpha$ and $L^\infty$ together with \eqref{eq:X-norm}, we obtain
$$
\left\lVert u(t)\right\rVert_{L^2}\leq \left\lVert u(t)\right\rVert_{L^\alpha}^{\frac{\alpha}{2}}\left\lVert u(t)\right\rVert_{L^\infty}^{1-\frac{\alpha}{2}}\leq (1+t)^{-\frac{n}{2}(\frac{1}{m}-\frac{1}{2})}\left\lVert u\right\rVert_{X(T)}
$$
for a.e. $t\in[0,T]$, which gives $X(T)\subset Y(T)$. Let $\{u_j\}^\infty_{j=1}\subset X(T,K)$ with $u_j\to u$ in $Y(T)$ as $j\to\infty$. Then, for a.e. $t\in[0,T]$, one has
$$
\|u_j(t)-u(t)\|_{L^2} \leq \| u_j-u\|_{Y(T)}\to0
$$
and
\begin{equation}\label{eq:X-ball-bound}
(1+t)^{\frac{n}{2}(\frac{1}{m}-\frac{1}{\alpha})}\| u_j(t)\|t_{L^\alpha}+(1+t)^{\frac{n}{2}(\frac{1}{m}-\frac{1}{2})+1}\| u_j(t)\|_{\dot{H}^2}+(1+t)^{\frac {n}{2m}}\| u_j(t)\|_{L^\infty}\leq K
\end{equation}
for any $j\in\mathbb{N}$. We fix a time $t$ as above. By weak compactness in $L^\alpha$ and $L^2$, together with weak-$*$ compactness in $L^\infty$, we may extract a subsequence. Since $u_j(t)\to u(t)$ in $L^2$ as $j\to\infty$, we have
$$
u_j(t)\to u(t) \quad \text{ and } \quad |\nabla|^2u_j(t)\to|\nabla|^2u(t)
$$
in the sense of distributions as $j\to\infty$. Hence, by the uniqueness of the distributional limit, we deduce that
$$
\begin{aligned}
u_{j_k}(t) &\text{ converges weakly to } u(t)
&& \text{ in } L^\alpha \quad && \text{ as } k\to\infty,\\
|\nabla|^2u_{j_k}(t) &\text{ converges weakly to } |\nabla|^2u(t)
&& \text{ in } L^2 \quad && \text{ as } k\to\infty,\\
u_{j_k}(t) &\text{ converges weak-$*$ to } u(t)
&& \text{ in } L^\infty \quad && \text{ as } k\to\infty.
\end{aligned}
$$
By the lower semicontinuity of the corresponding norms and \eqref{eq:X-ball-bound}, we get
$$
(1+t)^{\frac{n}{2}(\frac{1}{m}-\frac{1}{\alpha})}\left\lVert u(t)\right\rVert_{L^\alpha}+(1+t)^{\frac{n}{2}(\frac{1}{m}-\frac{1}{2})+1}\left\lVert u(t)\right\rVert_{\dot{H}^2}+(1+t)^{\frac {n}{2m}}\left\lVert u(t)\right\rVert_{L^\infty}\leq K.
$$
Taking the essential supremum over $t\in[0,T]$, we obtain $\left\lVert u\right\rVert_{X(T)}\leq K$. Hence, $u\in X(T,K)$, which proves that $X(T,K)$ is closed in $Y(T)$. This completes the proof.
\end{proof}

Next, we consider the operator $\Psi$ on $X(T)$ defined by $\Psi[u]:=u^{\mathrm{lin}}+\mathcal{G}[u]$. We are now going to prepare some ingredients regarding the linear and nonlinear terms.

\begin{lemma}\label{lem:linear-X}
Let $u^{\mathrm{lin}}$ be given by \eqref{eq:linear-solution}. Then
\begin{equation}\label{eq:linear-X-bound}
\big\| u^{\mathrm{lin}}\big\|_{X(\infty)}\lesssim \| (u_0,u_1)\|_{\mathcal{D}^{\alpha}_{m}}.
\end{equation}
\end{lemma}

\begin{proof}
We first consider the $L^\alpha$ component. Applying \eqref{eq:linear-Lq} with $r=m$, $q=\alpha$, and $s_1=s_2=0$, for $j=0$ and $j=1$ we obtain
$$
\begin{aligned}
\left\lVert D(t)(u_0+u_1)\right\rVert_{L^\alpha}\lesssim& (1+t)^{-\frac{n}{2}(\frac{1}{m}-\frac{1}{\alpha})}\left\lVert \chi_L(\nabla)(u_0+u_1)\right\rVert_{L^m}+\mathrm{e}^{-ct}\left\lVert \chi_H(\nabla)(u_0+u_1)\right\rVert_{H_\alpha^{\beta_\alpha-1}},\\
\left\lVert \partial_tD(t)u_0\right\rVert_{L^\alpha}\lesssim& (1+t)^{-\frac{n}{2}(\frac{1}{m}-\frac{1}{\alpha})-1}\left\lVert \chi_L(\nabla)u_0\right\rVert_{L^m}+\mathrm{e}^{-ct}\left\lVert \chi_H(\nabla)u_0\right\rVert_{H_\alpha^{\beta_\alpha}}.
\end{aligned}
$$
By $\beta_\alpha\leq1$, we may control the high-frequency terms by $\left\lVert u_0\right\rVert_{H_\alpha^{\beta_\alpha}}$ and $\left\lVert u_1\right\rVert_{L^\alpha}$. Since $m\leq\alpha\leq2$, by interpolation we have
$$
\left\lVert u_1\right\rVert_{L^\alpha}\lesssim \left\lVert u_1\right\rVert_{L^m}+\left\lVert u_1\right\rVert_{L^2}.
$$
Using also $\mathrm{e}^{-ct}\lesssim(1+t)^{-\frac{n}{2}(\frac{1}{m}-\frac{1}{\alpha})}$, we derive
\begin{equation}\label{eq:linear-alpha-bound}
\left\lVert u^{\mathrm{lin}}(t)\right\rVert_{L^\alpha}\lesssim (1+t)^{-\frac{n}{2}(\frac{1}{m}-\frac{1}{\alpha})}\left\lVert (u_0,u_1)\right\rVert_{\mathcal{D}^{\alpha}_{m}}.
\end{equation}
We next estimate the $\dot{H}^2$ component. Applying \eqref{eq:linear-Lq} with $r=m$, $q=2$, $s_1=2$, and $s_2=0$, one gets
$$
\begin{aligned}
\left\lVert |\nabla|^2D(t)(u_0+u_1)\right\rVert_{L^2} \lesssim& (1+t)^{-\frac{n}{2}(\frac{1}{m}-\frac{1}{2})-1}\left\lVert \chi_L(\nabla)(u_0+u_1)\right\rVert_{L^m}+\mathrm{e}^{-ct}\left\lVert |\nabla|^2\chi_H(\nabla)(u_0+u_1)\right\rVert_{H^{-1}},\\
\left\lVert |\nabla|^2\partial_tD(t)u_0\right\rVert_{L^2}\lesssim& (1+t)^{-\frac{n}{2}(\frac{1}{m}-\frac{1}{2})-2} \left\lVert \chi_L(\nabla)u_0\right\rVert_{L^m}+\mathrm{e}^{-ct}\left\lVert |\nabla|^2\chi_H(\nabla)u_0\right\rVert_{L^2}.
\end{aligned}
$$
For the high-frequency terms, using $\left\lVert |\nabla|^2\chi_H(\nabla)f\right\rVert_{H^{-1}}\lesssim \left\lVert f\right\rVert_{H^1}$ together with $\mathrm{e}^{-ct}\lesssim(1+t)^{-\frac{n}{2}(\frac{1}{m}-\frac{1}{2})-1}$, we arrive at
\begin{equation}\label{eq:linear-H2-bound}
\left\lVert u^{\mathrm{lin}}(t)\right\rVert_{\dot{H}^2} \lesssim (1+t)^{-\frac{n}{2}(\frac{1}{m}-\frac{1}{2})-1} \left\lVert (u_0,u_1)\right\rVert_{\mathcal{D}^{\alpha}_{m}}.
\end{equation}
It remains to estimate the $L^\infty$ component. Since $\beta_3=(n-1)/6$ and $1\leq n\leq4$, we have $n/3+\beta_3=(3n-1)/6<2$. We can therefore choose $d$ such that $n/3<d<2-\beta_3$. Applying \eqref{eq:linear-infty} with $r=m$, $q=3$, $s_1=s_2=0$ and $j=0,1$, we conclude
\begin{align}
\left\lVert D(t)(u_0+u_1)\right\rVert_{L^\infty}\lesssim& (1+t)^{-\frac {n}{2m}}\left\lVert \chi_L(\nabla)(u_0+u_1)\right\rVert_{L^m}+\mathrm{e}^{-ct}\left\lVert |\nabla|^d\chi_H(\nabla)(u_0+u_1)\right\rVert_{H_3^{\beta_3-1}}, \label{eq:linear-infty-components_1} \\
\left\lVert \partial_tD(t)u_0\right\rVert_{L^\infty}\lesssim& (1+t)^{-\frac {n}{2m}-1} \left\lVert \chi_L(\nabla)u_0\right\rVert_{L^m}+\mathrm{e}^{-ct}\left\lVert |\nabla|^d\chi_H(\nabla)u_0\right\rVert_{H_3^{\beta_3}}. \label{eq:linear-infty-components_2}
\end{align}
By the choice of $d$, we have $d+\beta_3-1<1$ and $d+\beta_3<2$. Then, using \eqref{eq:high-frequency-sobolev} with $(q,s)=(3,\beta_3-1)$ and $(q,s)= (3,\beta_3)$ one finds
\begin{align}
\left\lVert |\nabla|^d\chi_H(\nabla)(u_0+u_1)\right\rVert_{H_3^{\beta_3-1}} \lesssim& \left\lVert u_0\right\rVert_{H_3^2}+\left\lVert u_1\right\rVert_{H_3^1}, \label{eq:linear-infty-high_1} \\
\left\lVert |\nabla|^d\chi_H(\nabla)u_0\right\rVert_{H_3^{\beta_3}} \lesssim& \left\lVert u_0\right\rVert_{H_3^2}. \label{eq:linear-infty-high_2}
\end{align}
From \eqref{eq:linear-infty-components_1}, \eqref{eq:linear-infty-components_2}, \eqref{eq:linear-infty-high_1}, \eqref{eq:linear-infty-high_2} and $\mathrm{e}^{-ct}\lesssim(1+t)^{-n/(2m)}$ in \eqref{eq:linear-solution}, we have shown that
\begin{equation}\label{eq:linear-infty-bound}
\left\lVert u^{\mathrm{lin}}(t)\right\rVert_{L^\infty}\lesssim (1+t)^{-\frac {n}{2m}}\left\lVert (u_0,u_1)\right\rVert_{\mathcal{D}^{\alpha}_{m}}.
\end{equation}
Using \eqref{eq:linear-alpha-bound}, \eqref{eq:linear-H2-bound} and \eqref{eq:linear-infty-bound} in \eqref{eq:X-norm}, then taking the essential supremum over $t\geq0$, we may claim \eqref{eq:linear-X-bound}. In this way, our proof is complete.
\end{proof}

\begin{lemma}
Under the assumptions of Theorem \ref{thm:global}, the following estimates hold:
\begin{align}
&|\mathcal{N}_\mu(s)| \lesssim |s|^{p_m}\quad \text{ and } \quad |\mathcal{N}_\mu'(s)| \lesssim |s|^{p_m-1} \quad\text{  for all } s\in\mathbb{R}, \label{eq:NE-growth}\\
&|\mathcal{N}_\mu(w_1)-\mathcal{N}_\mu(w_2)| \lesssim |w_1-w_2|(|w_1|+|w_2|)^{p_m-1} \quad\text{ for } w_1,w_2\in\mathbb{R}. \label{eq:critical-lipschitz}
\end{align}
\end{lemma}

\begin{proof}
By \eqref{eq:finite-limsup} and the continuity of $\Lambda_\mu$ on $(0,s_0]$, we have $\displaystyle\sup_{0<s\leq s_0}\Lambda_\mu(s)<\infty$, which gives
\begin{equation}\label{eq:critical-h0-growth}
|h_0(s)|=s^p\mu(s)\lesssim s^{p_m}, \quad 0<s\leq s_0.
\end{equation}
Using \eqref{eq:modulus-derivative} together with \eqref{eq:critical-h0-growth}, we also obtain
\begin{equation}\label{eq:critical-h0-derivative}
|h_0'(s)|\leq (p+1)s^{p-1}\mu(s)\lesssim s^{p_m-1}, \quad 0<s\leq s_0.
\end{equation}
For $s\geq s_0$, a combination of \eqref{eq:p-growth-global} and $p<p_m$ leads to
\begin{equation}\label{eq:critical-h-large}
|h(s)|\lesssim s^p\leq s_0^{p-p_m}s^{p_m} \quad\text{ and }\quad |h'(s)|\lesssim s^{p-1}\leq s_0^{p-p_m}s^{p_m-1}.
\end{equation}
Since $h=h_0$ on $[0,s_0]$ and $\mathcal{N}_\mu(s)=h(|s|)$, we obtain \eqref{eq:NE-growth} by combining \eqref{eq:critical-h0-growth}, \eqref{eq:critical-h0-derivative} and \eqref{eq:critical-h-large}. Next, let us prove \eqref{eq:critical-lipschitz}. Obviously, one has
$$
\mathcal{N}_\mu(w_1)-\mathcal{N}_\mu(w_2)=\int_{w_2}^{w_1} \mathcal{N}_\mu'(s) ds=(w_1-w_2)\int_0^1 \mathcal{N}_\mu'\bigl(\rho w_1+ (1-\rho)w_2\bigr) d\rho.
$$
Since $|\rho w_1+ (1-\rho)w_2|\leq |w_1|+|w_2|$ for $\rho\in[0,1]$, it follows from \eqref{eq:NE-growth} that
$$
|\mathcal{N}_\mu(w_1)-\mathcal{N}_\mu(w_2)|\lesssim |w_1-w_2|(|w_1|+|w_2|)^{p_m-1},
$$
which is to verify \eqref{eq:critical-lipschitz}.
\end{proof}

\begin{lemma}
Let $u\in X(T)$. If $1\leq\gamma<\infty$ satisfies $\gamma p_m\geq\alpha$, then it holds
\begin{equation} \label{eq:N-Lgamma}
\left\lVert \mathcal{N}_\mu(u(t))\right\rVert_{L^\gamma}\leq C(1+t)^{-1-\frac {n}{2}(\frac{1}{m}-\frac{1}{\gamma})}\left\lVert u\right\rVert_{X(T)}^{p_m}
\end{equation}
for a.e. $t\in[0,T]$, where $C>0$ is independent of $T$, $t$ and $u$.
\end{lemma}

\begin{proof}
Thanks to $\gamma p_m\geq\alpha$, using \eqref{eq:NE-growth} together with an interpolation between $L^\alpha$ and $L^\infty$, we achieve
$$
\left\lVert \mathcal{N}_\mu(u(t))\right\rVert_{L^\gamma}\lesssim \left\lVert u(t)\right\rVert_{L^{\gamma p_m}}^{p_m}\leq \left\lVert u(t)\right\rVert_{L^\alpha}^{\frac{\alpha}{\gamma}}\left\lVert u(t)\right\rVert_{L^\infty}^{p_m-\frac{\alpha}{\gamma}}
$$
for a.e. $t\in[0,T]$. By \eqref{eq:X-norm} and $p_m=1+2m/n$, we obtain \eqref{eq:N-Lgamma} to complete the proof.
\end{proof}

\begin{lemma}
Let $u\in X(T)$. Assume $2\leq\theta<\infty$ if $n=1,2$ and $2\leq\theta\leq (2n)/(n-2)$ if $n=3,4$. Then, for a.e. $t\in[0,T]$, the following estimates hold:
\begin{align}
\left\lVert \nabla u(t)\right\rVert_{L^\theta}\leq & C(1+t)^{-\frac{n}{2}(\frac{1}{m}-\frac{1}{\theta})-\frac{1}{2}}\left\lVert u\right\rVert_{X(T)},\label{eq:grad-u}\\
\left\lVert \nabla \mathcal{N}_\mu(u(t))\right\rVert_{L^\theta}\leq &C(1+t)^{-\frac{n}{2}(\frac{1}{m}-\frac{1}{\theta})-\frac{3}{2}}\left\lVert u\right\rVert_{X(T)}^{p_m},\label{eq:grad-N}
\end{align}
where $C>0$ is independent of $T$ and $u$.
\end{lemma}

\begin{proof}
After applying Proposition \ref{prop:GN} with $q=\theta$, $q_0=\alpha$, $q_1=2$, $s=1$ and $a=2$, we obtain
$$
\omega_1=\frac{\frac{1}{\alpha}-\frac{1}{\theta}+\frac{1}{n}}{\frac{1}{\alpha}-\frac{1}{2}+\frac{2}{n}}.
$$
By $\alpha\leq2$ and $\theta\geq2$, we have $\omega_1\geq1/2$, moreover, $\omega_1\leq1$ if and only if $1/\theta \geq 1/2-1/n$. This holds for any $\theta\geq2$ when $n=1,2$, while for $n=3,4$ it is equivalent to $\theta\leq2n/(n-2)$. Hence, it follows that
$$
\left\lVert \nabla u(t)\right\rVert_{L^\theta}\lesssim \left\lVert u(t)\right\rVert_{L^\alpha}^{1-\omega_1}\left\lVert u(t)\right\rVert_{\dot{H}^2}^{\omega_1},
$$
which gives \eqref{eq:grad-u} by using \eqref{eq:X-norm}. Next, by $\alpha\leq2\leq\theta$ an interpolation between $L^\alpha$ and $L^\infty$ together with \eqref{eq:grad-u} leads to $u(t)\in W^{1,\theta}\cap L^\infty$. Taking account of $\mathcal{N}_\mu\in\mathcal{C}^1(\mathbb{R})$, we apply the Sobolev chain rule and \eqref{eq:NE-growth} to get
$$
\left\lVert \nabla \mathcal{N}_\mu(u(t))\right\rVert_{L^\theta}\lesssim \left\lVert u(t)\right\rVert_{L^\infty}^{p_m-1}\left\lVert \nabla u(t)\right\rVert_{L^\theta}.
$$
By \eqref{eq:grad-u} and \eqref{eq:X-norm} together with the fact $n(p_m-1)/(2m)=1$, we arrive at \eqref{eq:grad-N}. This completes our proof.
\end{proof}

\begin{proposition}\label{prop:mapping}
Under the assumptions of Theorem \ref{thm:global}, for any $T>0$ and $u\in X(T)$ the nonlinear part satisfies $\mathcal{G}[u]\in X(T)$ and the following estimate holds:
\begin{equation}\label{eq:mapping-estimate}
\left\lVert \mathcal{G}[u]\right\rVert_{X(T)} \leq C\left\lVert u\right\rVert_{X(T)}^{p_m}, \text{ where } C \text{ is independent of } T \text{ and }u.
\end{equation}
\end{proposition}

\begin{proof}
Applying \eqref{eq:linear-Lq} with $j=0$, $q=s_1=2$, $(r,s_2)=(1,0)$ on $[0,t/2]$ and $(r,s_2)=(2,1)$ on $[t/2,t]$, we obtain
$$
\begin{aligned}
\left\lVert \mathcal{G}[u](t)\right\rVert_{\dot{H}^2} \lesssim & \int_0^{t/2}(1+t-\tau)^{-\frac{n}{4}-1} \left\lVert \mathcal{N}_\mu(u(\tau))\right\rVert_{L^1}d\tau+\int_{t/2}^t(1+t-\tau)^{-\frac{1}{2}} \left\lVert \nabla \mathcal{N}_\mu(u(\tau))\right\rVert_{L^2}d\tau\\
&+\int_0^t \mathrm{e}^{-c(t-\tau)} \left\lVert \mathcal{N}_\mu(u(\tau))\right\rVert_{H^1}d\tau.
\end{aligned}
$$
For the last integral, we have used $\beta_2=0$ and $\left\lVert |\nabla|^2\chi_H(\nabla)f\right\rVert_{H_2^{-1}} \lesssim \left\lVert f\right\rVert_{H^1}$.
Using \eqref{eq:N-Lgamma} with $\gamma=1$ and \eqref{eq:grad-N} with $\theta=2$, one has
\begin{align}
\int_0^{t/2}(1+t-\tau)^{-\frac {n}{4}-1} \left\lVert \mathcal{N}_\mu(u(\tau))\right\rVert_{L^1}d\tau \lesssim& (1+t)^{-\frac{n}{2}(\frac{1}{m}-\frac{1}{2})-1}\left\lVert u\right\rVert_{X(T)}^{p_m}, \label{eq:duhamel-H2-low_1}\\
\int_{t/2}^t(1+t-\tau)^{-\frac{1}{2}} \left\lVert \nabla \mathcal{N}_\mu(u(\tau))\right\rVert_{L^2}d\tau \lesssim& (1+t)^{-\frac{n}{2}(\frac{1}{m}-\frac{1}{2})-\frac{3}{2}} \left\lVert u\right\rVert_{X(T)}^{p_m} \int_0^{t/2}(1+s)^{-\frac{1}{2}}ds \notag\\
\lesssim& (1+t)^{-\frac{n}{2}(\frac{1}{m}-\frac{1}{2})-1}\left\lVert u\right\rVert_{X(T)}^{p_m}, \label{eq:duhamel-H2-low_2}
\end{align}
by noticing that
$$
0<\frac{n}{2}\left(1-\frac{1}{m}\right)\leq1 \quad \text{ and } \quad \frac{n}{4}+1-\frac{n}{2}\left(1-\frac{1}{m}\right)=\frac{n}{2}\left(\frac{1}{m}-\frac{1}{2}\right)+1.
$$
For the high-frequency part, using \eqref{eq:N-Lgamma} with $\gamma=2$ and \eqref{eq:grad-N} with $\theta=2$, we get
\begin{equation}\label{eq:N-H1}
\left\lVert \mathcal{N}_\mu(u(\tau))\right\rVert_{H^1} \lesssim \left(\left\lVert \mathcal{N}_\mu(u(\tau))\right\rVert_{L^2}+\left\lVert \nabla \mathcal{N}_\mu(u(\tau))\right\rVert_{L^2}\right)\lesssim (1+\tau)^{-\frac{n}{2}(\frac{1}{m}-\frac{1}{2})-1}\left\lVert u\right\rVert_{X(T)}^{p_m}.
\end{equation}
After combining \eqref{eq:duhamel-H2-low_1} and \eqref{eq:duhamel-H2-low_2} with \eqref{eq:N-H1} and applying Lemma \ref{lem:exp-convolution}, we arrive at
\begin{equation}\label{eq:H2-final}
\left\lVert \mathcal{G}[u](t)\right\rVert_{\dot{H}^2}\lesssim (1+t)^{-\frac{n}{2}(\frac{1}{m}-\frac{1}{2})-1}\left\lVert u\right\rVert_{X(T)}^{p_m}.
\end{equation}
Let us now consider the $L^\infty$ component. We choose $d$ as in the proof of Lemma \ref{lem:linear-X}, i.e. $n/3<d<2-\beta_3$. Since $d+\beta_3-1<1$, the application of \eqref{eq:high-frequency-sobolev} with $q=3$ and $s=\beta_3-1$ gives
$$
\left\lVert |\nabla|^d\chi_H(\nabla)f\right\rVert_{H_3^{\beta_3-1}} \lesssim \left\lVert f\right\rVert_{H_3^1}.
$$
Using \eqref{eq:linear-infty} with $q=3$, $j=s_1=s_2=0$, $r=1$ on $[0,t/2]$ and $r=3$ on $[t/2,t]$, we conclude
\begin{align}\label{eq:duhamel-infty-split}
\left\lVert \mathcal{G}[u](t)\right\rVert_{L^\infty} \lesssim & \int_0^{t/2}(1+t-\tau)^{-\frac{n}{2}} \left\lVert \mathcal{N}_\mu(u(\tau))\right\rVert_{L^1} d\tau+\int_{t/2}^t(1+t-\tau)^{-\frac{n}{6}} \left\lVert \mathcal{N}_\mu(u(\tau))\right\rVert_{L^3} d\tau \notag\\
&+\int_0^t \mathrm{e}^{-c(t-\tau)} \left\lVert \mathcal{N}_\mu(u(\tau))\right\rVert_{H_3^1} d\tau.
\end{align}
By \eqref{eq:N-Lgamma} with $\gamma=1$ and $\gamma=3$, one has
\begin{align}
\int_0^{t/2}(1+t-\tau)^{-\frac{n}{2}}\left\lVert \mathcal{N}_\mu(u(\tau))\right\rVert_{L^1} d\tau \lesssim& (1+t)^{-\frac {n}{2m}}\left\lVert u\right\rVert_{X(T)}^{p_m}, \label{eq:duhamel-infty-low_1} \\
\int_{t/2}^t(1+t-\tau)^{-\frac{n}{6}}\left\lVert \mathcal{N}_\mu(u(\tau))\right\rVert_{L^3} d\tau\lesssim& (1+t)^{-1-\frac{n}{2}(\frac{1}{m}-\frac{1}{3})} \left\lVert u\right\rVert_{X(T)}^{p_m} \int_0^{t/2}(1+s)^{-\frac{n}{6}} ds \notag\\
\lesssim& (1+t)^{-\frac {n}{2m}} \left\lVert u\right\rVert_{X(T)}^{p_m}, \label{eq:duhamel-infty-low_2}
\end{align}
where we have utilized $n/6<1$. Moreover, using \eqref{eq:N-Lgamma} and \eqref{eq:grad-N} with $\gamma=\theta=3$ one achieves
$$
\left\lVert \mathcal{N}_\mu(u(\tau))\right\rVert_{H_3^1} \lesssim \left(\left\lVert \mathcal{N}_\mu(u(\tau))\right\rVert_{L^3}+\left\lVert \nabla \mathcal{N}_\mu(u(\tau))\right\rVert_{L^3}\right)\lesssim (1+\tau)^{-1-\frac{n}{2}(\frac{1}{m}-\frac{1}{3})} \left\lVert u\right\rVert_{X(T)}^{p_m}.
$$
Due to $1+\frac{n}{2}(\frac{1}{m}-\frac{1}{3})>\frac{n}{2m}$, Lemma \ref{lem:exp-convolution} leads to
\begin{equation}\label{eq:duhamel-infty-high}
\int_0^t \mathrm{e}^{-c(t-\tau)}\left\lVert \mathcal{N}_\mu(u(\tau))\right\rVert_{H_3^1} d\tau\lesssim (1+t)^{-1-\frac{n}{2}(\frac{1}{m}-\frac{1}{3})}\left\lVert u\right\rVert_{X(T)}^{p_m}\lesssim (1+t)^{-\frac {n}{2m}}\left\lVert u\right\rVert_{X(T)}^{p_m}.
\end{equation}
Plugging \eqref{eq:duhamel-infty-low_1}, \eqref{eq:duhamel-infty-low_2} and \eqref{eq:duhamel-infty-high} in \eqref{eq:duhamel-infty-split}, we obtain
\begin{equation}\label{eq:Linfty-final}
\left\lVert \mathcal{G}[u](t)\right\rVert_{L^\infty}\lesssim (1+t)^{-\frac {n}{2m}} \left\lVert u\right\rVert_{X(T)}^{p_m}.
\end{equation}
Finally, let us consider the $L^\alpha$ component. By $\beta_\alpha\leq1$, one observes $\left\lVert \chi_H(\nabla)f\right\rVert_{H_\alpha^{\beta_\alpha-1}} \lesssim \left\lVert f\right\rVert_{L^\alpha}$. Applying \eqref{eq:linear-Lq} with $j=0$, $(r,q,s_1,s_2)=(1,\alpha,0,0)$ on $[0,t/2]$ and $(\alpha,\alpha,0,0)$ on $[t/2,t]$, we get
\begin{align}\label{eq:duhamel-alpha-split}
\left\lVert \mathcal{G}[u](t)\right\rVert_{L^\alpha}\lesssim& \int_0^{t/2} (1+t-\tau)^{-\frac {n}{2}(1-\frac{1}{\alpha})} \left\lVert \mathcal{N}_\mu(u(\tau))\right\rVert_{L^1} d\tau+\int_{t/2}^t \left\lVert \mathcal{N}_\mu(u(\tau))\right\rVert_{L^\alpha} d\tau \notag\\
&+\int_0^t \mathrm{e}^{-c(t-\tau)}\left\lVert \mathcal{N}_\mu(u(\tau))\right\rVert_{L^\alpha} d\tau.
\end{align}
After using \eqref{eq:N-Lgamma} with $\gamma=1$ and $\gamma=\alpha$, one derives
\begin{equation}\label{eq:duhamel-alpha-low}
\int_0^{t/2} (1+t-\tau)^{-\frac {n}{2}(1-\frac{1}{\alpha})} \left\lVert \mathcal{N}_\mu(u(\tau))\right\rVert_{L^1} d\tau + \int_{t/2}^t \left\lVert \mathcal{N}_\mu(u(\tau))\right\rVert_{L^\alpha} d\tau \lesssim (1+t)^{-\frac{n}{2}(\frac{1}{m}-\frac{1}{\alpha})} \left\lVert u\right\rVert_{X(T)}^{p_m}.
\end{equation}
For the remaining term, applying Lemma \ref{lem:exp-convolution} together with \eqref{eq:N-Lgamma} for $\gamma=\alpha$, we have
\begin{equation}\label{eq:duhamel-alpha-high}
\int_0^t \mathrm{e}^{-c(t-\tau)} \left\lVert \mathcal{N}_\mu(u(\tau))\right\rVert_{L^\alpha} d\tau \lesssim (1+t)^{-1-\frac{n}{2}(\frac{1}{m}-\frac{1}{\alpha})}\left\lVert u\right\rVert_{X(T)}^{p_m} \lesssim (1+t)^{-\frac{n}{2}(\frac{1}{m}-\frac{1}{\alpha})}\left\lVert u\right\rVert_{X(T)}^{p_m}.
\end{equation}
Replacing \eqref{eq:duhamel-alpha-low} and \eqref{eq:duhamel-alpha-high} into \eqref{eq:duhamel-alpha-split}, one gets
\begin{equation}\label{eq:Lalpha-final}
\left\lVert \mathcal{G}[u](t)\right\rVert_{L^\alpha} \lesssim (1+t)^{-\frac{n}{2}(\frac{1}{m}-\frac{1}{\alpha})}\left\lVert u\right\rVert_{X(T)}^{p_m}.
\end{equation}
From \eqref{eq:H2-final}, \eqref{eq:Linfty-final}, and \eqref{eq:Lalpha-final}, we obtain $\left\lVert \mathcal{G}[u]\right\rVert_{X(T)} \leq C\left\lVert u\right\rVert_{X(T)}^{p_m}$, where $C$ is independent of $T$. This gives the desired estimate \eqref{eq:mapping-estimate} to complete our proof.
\end{proof}

\begin{proposition} \label{prop:contraction}
There exists $C>0$, independent of $T$ and $K$, such that for any $T>0$, $K>0$ and all $u,v\in X(T,K)$, it holds
\begin{equation}\label{eq:contraction}
\left\lVert \Psi[u]-\Psi[v]\right\rVert_{Y(T)} \leq CK^{p_m-1}\left\lVert u-v\right\rVert_{Y(T)}.
\end{equation}
\end{proposition}

\begin{proof}
From the definition of $\Psi$, we have $\Psi[u](t)-\Psi[v](t)=\mathcal{G}[u](t)-\mathcal{G}[v](t)$. Choosing
$$
0<\kappa<\min\left\{1,\frac {n}{4},\frac {m}{\alpha}\right\}, \quad \eta:=\frac{n}{2\kappa}, \quad \frac{1}{\sigma}:=\frac{1}{2}+\frac{1}{\eta},
$$
one realizes that $\eta>2$ and hence $1<\sigma<2$. Moreover, we have $q:=\eta(p_m-1)=m/\kappa>\alpha$. For $w\in X(T,K)$, an interpolation between $L^\alpha$ and $L^\infty$ gives
$$
\left\lVert w(t)\right\rVert_{L^q} \leq \left\lVert w(t)\right\rVert_{L^\alpha}^\frac{\alpha}{q} \left\lVert w(t)\right\rVert_{L^\infty}^{1-\frac{\alpha}{q}} \leq K(1+t)^{-\frac{n}{2}(\frac{1}{m}-\frac{1}{q})}.
$$
Since $q=\eta(p_m-1)=m/\kappa$, it follows that
$$
\left\lVert w(t)\right\rVert_{L^{\eta(p_m-1)}}^{p_m-1}\leq K^{p_m-1}(1+t)^{-1+\kappa}.
$$
Using \eqref{eq:critical-lipschitz} and H\"older's inequality, we get
$$
\left\lVert \mathcal{N}_\mu(u(t))-\mathcal{N}_\mu(v(t))\right\rVert_{L^\sigma} \lesssim K^{p_m-1}(1+t)^{-1+\kappa} \left\lVert u-v\right\rVert_{Y(T)}.
$$
For the $L^2$ estimate, using \eqref{eq:critical-lipschitz} together with the $L^\infty$ bound in \eqref{eq:X-norm} and $n(p_m-1)/(2m)=1$, we obtain
$$
\left\lVert \mathcal{N}_\mu(u(t))-\mathcal{N}_\mu(v(t))\right\rVert_{L^2}\lesssim K^{p_m-1}(1+t)^{-1}\left\lVert u-v\right\rVert_{Y(T)}.
$$
Set $F(\tau):=\mathcal{N}_\mu(u(\tau))-\mathcal{N}_\mu(v(\tau))$. From the fact that
$$
\frac {n}{2}\left(\frac{1}{\sigma}-\frac{1}{2}\right)=\kappa, \quad \left\lVert \chi_H(\nabla)F\right\rVert_{H^{-1}}\lesssim \left\lVert F\right\rVert_{L^2},
$$
we apply Lemma \ref{lem:linear-general} with $q=2$, $r=\sigma$, and $s_1=s_2=0$ to gain
\begin{align*}
\left\lVert \mathcal{G}[u](t)-\mathcal{G}[v](t)\right\rVert_{L^2} \lesssim & K^{p_m-1}\left\lVert u-v\right\rVert_{Y(T)} \int_0^t(1+t-\tau)^{-\kappa} (1+\tau)^{-1+\kappa}d\tau \\
&+K^{p_m-1}\left\lVert u-v\right\rVert_{Y(T)} \int_0^t \mathrm{e}^{-c(t-\tau)}(1+\tau)^{-1}d\tau.
\end{align*}
For the second integral, applying Lemma \ref{lem:exp-convolution} we obtain
\begin{equation}\label{eq:contraction-high}
\int_0^t \mathrm{e}^{-c(t-\tau)}(1+\tau)^{-1}d\tau \lesssim (1+t)^{-1}\lesssim 1.
\end{equation}
To control the first one, using $0<\kappa<1$ and splitting the integral at $t/2$, for $t\geq0$ one derives
\begin{align}
\int_0^{t/2}(1+t-\tau)^{-\kappa}(1+\tau)^{-1+\kappa}d\tau \lesssim& (1+t)^{-\kappa} \int_0^{t/2}(1+\tau)^{-1+\kappa}d\tau\lesssim 1, \label{eq:contraction-low_1} \\
\int_{t/2}^t(1+t-\tau)^{-\kappa}(1+\tau)^{-1+\kappa}d\tau \lesssim& (1+t)^{-1+\kappa} \int_0^{t/2}(1+s)^{-\kappa}ds\lesssim 1. \label{eq:contraction-low_2}
\end{align}
From \eqref{eq:contraction-high}, \eqref{eq:contraction-low_1} and \eqref{eq:contraction-low_2}, taking the essential supremum over $t\in[0,T]$ we conclude \eqref{eq:contraction} to complete our proof.
\end{proof}

\begin{proof}[Proof of Theorem \ref{thm:global}]
At first, we have shown the following estimate for any $T>0$ by Lemma \ref{lem:linear-X}:
$$
\left\lVert u^{\mathrm{lin}}\right\rVert_{X(T)}\leq C_0\left\lVert (u_0,u_1)\right\rVert_{\mathcal{D}^{\alpha}_{m}},
$$
where $C_0$ is independent of $T$. Using Propositions \ref{prop:mapping} and \ref{prop:contraction}, we obtain the following estimates:
\begin{align}
\left\lVert \Psi[u]\right\rVert_{X(T)} \leq & C_0E+C_1\left\lVert u\right\rVert_{X(T)}^{p_m},\label{eq:fixed-map}\\
\left\lVert \Psi[u]-\Psi[v]\right\rVert_{Y(T)} \leq & C_2K^{p_m-1}\left\lVert u-v\right\rVert_{Y(T)} \label{eq:fixed-contract}
\end{align} 
for any $u,v\in X(T,K)$, where $C_1$ and $C_2$ are independent of $T$ and $K$. Let us choose a sufficiently small constant $K_*>0$ such that $\max\{C_1,C_2\}K_*^{p_m-1}\leq1/2$, and set $\varepsilon_0:=K_*/(2C_0)$. If $\left\lVert (u_0,u_1)\right\rVert_{\mathcal{D}^{\alpha}_{m}}\leq\varepsilon_0$, then $C_0E\leq K_*/2$. From \eqref{eq:fixed-map} and \eqref{eq:fixed-contract}, one has
$$
\left\lVert \Psi[u]\right\rVert_{X(T)}\leq K_*, \quad \left\lVert \Psi[u]-\Psi[v]\right\rVert_{Y(T)} \leq\frac{1}{2}\left\lVert u-v\right\rVert_{Y(T)}
$$
for any $u,v\in X(T,K_*)$. Therefore, $\Psi$ is a contraction on $X(T,K_*)$ with respect to the metric induced by the norm of $Y(T)$. Thanks to Lemma \ref{lem:closed}, $X(T,K_*)$ is a non-empty closed subset of the Banach space $Y(T)$. For this reason, applying Banach's fixed-point theorem, we obtain a unique fixed point $u_T\in X(T,K_*)$ of $\Psi$, which is a mild solution on $[0,T]$. Due to the independence of $K_*$ from $T$, for any $0<T_1<T_2$, both $u_{T_1}$ and the restriction of $u_{T_2}$ to $[0,T_1]$ belong to $X(T_1,K_*)$ and satisfy the same fixed-point equation. By the uniqueness of the fixed point in $X(T_1,K_*)$, we have $u_{T_1}=u_{T_2}$ in $Y(T_1)$. Hence, these solutions define a global mild solution $u\in X(\infty)$. For any $T>0$, we use the fixed-point identity and Proposition \ref{prop:mapping} to claim
$$
\left\lVert u\right\rVert_{X(T)} \leq C_0\left\lVert (u_0,u_1)\right\rVert_{\mathcal{D}^{\alpha}_{m}}+C_1\left\lVert u\right\rVert_{X(T)}^{p_m} \leq C_0\left\lVert (u_0,u_1)\right\rVert_{\mathcal{D}^{\alpha}_{m}}+\frac{1}{2}\left\lVert u\right\rVert_{X(T)}.
$$
Thus, it follows that $\left\lVert u\right\rVert_{X(T)} \leq2C_0 \left\lVert (u_0,u_1)\right\rVert_{\mathcal{D}^{\alpha}_{m}}$ for $T>0$. Taking the supremum over $T>0$, we arrive at
\begin{equation}\label{eq:global-X-bound}
\left\lVert u\right\rVert_{X(\infty)} \leq2C_0 \left\lVert (u_0,u_1)\right\rVert_{\mathcal{D}^{\alpha}_{m}}.
\end{equation}

Next, let us prove that
$$
u\in\mathcal{C}([0,\infty);H^2\cap L^\alpha)\cap\mathcal{C}^1([0,\infty);H^1).
$$
Let $T>0$. From \eqref{eq:L-formula} and the identity
$$
\partial_t^2\mathcal{L}(t,\xi)=(1/4-|\xi|^2)\mathcal{L}(t,\xi),
$$
we have
\begin{equation}\label{eq:time-multiplier-bound}
\sup_{\substack{0\leq t\leq T\\ \xi\in\mathbb{R}^n}}\langle\xi\rangle^{1-j}\left|\partial_t^j\left(\mathrm{e}^{-t/2}\mathcal{L}(t,\xi)\right)\right|\leq C_T, \quad j=0,1,2.
\end{equation}
Applying \eqref{eq:linear-Lq} with $r=q=\alpha$, $s_1=s_2=0$ and $j=0,1$, together with $\beta_\alpha\leq1$, we arrive at
\begin{equation}\label{eq:time-alpha-bound}
\left\lVert D(t)f\right\rVert_{L^\alpha}\leq C_T\left\lVert f\right\rVert_{L^\alpha}, \quad \left\lVert\partial_tD(t)f\right\rVert_{L^\alpha}\leq C_T\left\lVert f\right\rVert_{H_\alpha^{\beta_\alpha}}, \quad 0\leq t\leq T.
\end{equation}
From \eqref{eq:D-fourier}, \eqref{eq:time-multiplier-bound} and \eqref{eq:time-alpha-bound}, using Plancherel's theorem, the dominated convergence theorem as well as a density argument, we obtain
$$
u^{\mathrm{lin}}\in\mathcal{C}([0,T];H^2\cap L^\alpha)\cap\mathcal{C}^1([0,T];H^1).
$$
We put $F_1(t):=\mathcal{N}_\mu(u(t))$. By \eqref{eq:N-H1} and \eqref{eq:N-Lgamma} with $\gamma=\alpha$, we get
$$
F_1\in L^1_{\mathrm{loc}}([0,\infty);H^1\cap L^\alpha).
$$
From \eqref{eq:time-multiplier-bound} and \eqref{eq:time-alpha-bound}, we have
$$
\left\lVert D(s)f\right\rVert_{H^2\cap L^\alpha}+\left\lVert\partial_sD(s)f\right\rVert_{H^1}\leq C_T\left\lVert f\right\rVert_{H^1\cap L^\alpha}, \quad 0\leq s\leq T.
$$
The strong continuity of $D(s):H^1\cap L^\alpha\to H^2\cap L^\alpha$ as well as $\partial_sD(s):H^1\to H^1$ on $[0,T]$ follows from \eqref{eq:D-fourier}, \eqref{eq:time-multiplier-bound} and \eqref{eq:time-alpha-bound} via a density argument. Applying the dominated convergence theorem we obtain
$$
\mathcal{G}[u]\in\mathcal{C}([0,T];H^2\cap L^\alpha).
$$
Denoting
$$F_2(t):= \int_0^t\partial_tD(t-\tau)F_1(\tau)d\tau$$
An analogous application of the dominated convergence theorem in $H^1$ gives
\begin{equation}\label{eq:duhamel-time-continuity}
F_2 \in\mathcal{C}([0,T];H^1).
\end{equation}
To justify the time differentiation of $\mathcal{G}[u]$, we notice that \eqref{eq:time-multiplier-bound} yields
$$
\int_0^t\int_\tau^t\left\lVert\partial_sD(s-\tau)F_1(\tau)\right\rVert_{H^1}dsd\tau\leq C_T T\int_0^T\left\lVert F_1(\tau)\right\rVert_{H^1}d\tau<\infty
$$
for any $t\in[0,T]$. Taking account of $D(0)=0$, the employment of Fubini's theorem in $H^1$ leads to
\begin{equation}\label{eq:duhamel-fubini}
\mathcal{G}[u](t)=\int_0^t\int_\tau^t\partial_sD(s-\tau)F_1(\tau)dsd\tau=\int_0^t\left(\int_0^s\partial_sD(s-\tau)F_1(\tau)d\tau\right)ds.
\end{equation}
Combining \eqref{eq:duhamel-time-continuity} with \eqref{eq:duhamel-fubini} we arrive at
\begin{equation}\label{eq:duhamel-time-derivative}
\mathcal{G}[u]\in\mathcal{C}^1([0,T];H^1) \quad\text{ and }\quad  \partial_t\mathcal{G}[u](t)=\int_0^t\partial_tD(t-\tau)F(\tau)d\tau.
\end{equation}
Because $T>0$ is arbitrary, from \eqref{eq:duhamel-formula} we may choose a representative of $u$ such that
$$
u\in\mathcal{C}([0,\infty);H^2\cap L^\alpha)\cap\mathcal{C}^1([0,\infty);H^1).
$$
The definition of $\mathcal{G}[u]$ together with \eqref{eq:duhamel-time-derivative} gives $\mathcal{G}[u](0)=\partial_t\mathcal{G}[u](0)=0$. Using \eqref{eq:linear-solution}, \eqref{eq:duhamel-formula} and the fact $D(0)=0$, $\partial_tD(0)=I$, $\partial_t^2D(0)=-I$, we deduce that $u(0)=u_0$ and $u_t(0)=u_1$. Moreover, from \eqref{eq:global-X-bound} and \eqref{eq:X-norm}, we may conclude the decay estimates in Theorem \ref{thm:global} for a.e. $t\geq0$. \medskip

Finally, we need to prove uniqueness in the class of function spaces stated in Theorem \ref{thm:global}. Let $v$ be another global mild solution in the same class with the same initial data. Put $w=u-v$. For any $T>0$, using \eqref{eq:critical-lipschitz} together with $u,v\in L^\infty([0,T];L^\infty)$, we have
$$
\left\lVert \mathcal{N}_\mu(u(t))-\mathcal{N}_\mu(v(t))\right\rVert_{L^2}\leq C_T\left\lVert w(t)\right\rVert_{L^2} \quad \text{ for a.e. } t\in[0,T].
$$
From \eqref{eq:duhamel-formula}, applying \eqref{eq:linear-Lq} with $r=q=2$, $s_1=s_2=0$ and $j=0$, we arrive at
\begin{equation}\label{eq:uniqueness-gronwall}
\left\lVert w(t)\right\rVert_{L^2}\leq C_T\int_0^t\left\lVert\mathcal{N}_\mu(u(\tau))-\mathcal{N}_\mu(v(\tau))\right\rVert_{L^2}d\tau \leq C_T\int_0^t\left\lVert w(\tau)\right\rVert_{L^2}d\tau
\end{equation}
for a.e. $t\in[0,T]$. Since $w\in\mathcal{C}([0,T];L^2)$, the estimate \eqref{eq:uniqueness-gronwall} holds for all $t\in[0,T]$. Applying Gronwall's inequality to \eqref{eq:uniqueness-gronwall}, we obtain $w=0$ on $[0,T]$. Because $T>0$ is arbitrary, we deduce that $u=v$ on $[0,\infty)$. Summarizing, the proof of Theorem \ref{thm:global} is established.
\end{proof}

\begin{remark}
{\rm
We compare our argument with the $L^1$ critical-modulus problem considered in \cite{EGR2020,Girardi2025,TangDuong2026}. For the $L^1$-critical nonlinearity $|u|^{1+2/n}\mu(|u|)$, the corresponding decay bounds for sufficiently small solutions give
$$
\left\lVert |u(t)|^{1+\frac{2}{n}} \mu(|u(t)|)\right\rVert_{L^1} \leq \mu\bigl(\left\lVert u(t)\right\rVert_{L^\infty}\bigr) \left\lVert u(t)\right\rVert_{L^{1+\frac{2}{n}}}^{1+\frac{2}{n}} \lesssim (1+t)^{-1} \mu\left(C(1+t)^{-\frac{n}{2}}\right),
$$
where $0<C\leq s_0$ is fixed by the small-data bound. The finiteness of the time integral $\int_0^\infty (1+\tau)^{-1} \mu\bigl(C(1+\tau)^{-n/2}\bigr) d\tau$ is equivalent to the Dini condition near zero. In the finite-limsup case of the present $L^m$ setting with $m>1$, we have
$$
\left\lVert \mathcal{N}_\mu(u(t))\right\rVert_{L^1} \lesssim (1+t)^{-1+\frac{n}{2}(1-\frac{1}{m})} \left\lVert u\right\rVert_{X(T)}^{p_m}, \quad \frac{n}{2}\left(1-\frac{1}{m}\right)>0.
$$
Using the low-frequency part of the linear $L^1$-$L^q$ estimate on $[0,t/2]$, we obtain, for $q$ as in the proof of Proposition \ref{prop:mapping},
\begin{equation}\label{eq:early-time-convolution}
\int_0^{t/2} (1+t-\tau)^{-\frac{n}{2}(1-\frac{1}{q})} (1+\tau)^{-1+\frac{n}{2}(1-\frac{1}{m})} d\tau \lesssim (1+t)^{-\frac{n}{2}(\frac{1}{m}-\frac{1}{q})}.
\end{equation}
Combining \eqref{eq:early-time-convolution} with the low-frequency estimates \eqref{eq:duhamel-H2-low_2}, \eqref{eq:duhamel-infty-low_2} and \eqref{eq:duhamel-alpha-low}, together with the high-frequency estimates derived from \eqref{eq:N-H1} and Lemma \ref{lem:exp-convolution}, as well as \eqref{eq:duhamel-infty-high} and \eqref{eq:duhamel-alpha-high}, we obtain \eqref{eq:mapping-estimate} without imposing the Dini condition on $\mu$.}
\end{remark}

\section{Non-existence part of global solutions} \label{sec:blowup}
To prove Theorem \ref{thm:blowup}, we recall the following generalized Jensen's inequality.
\begin{lemma}[Lemma 8, \cite{EGR2020}] \label{lem:jensen}
Let $\lambda=\lambda(x)$ be a defined and nonnegative function almost everywhere on $\Omega$, provided that $\lambda$ is positive in a set of positive measure. Then, for each convex function $\Phi$ on $\mathbb{R}$ the following inequality holds:
$$
\Phi\left(\frac{\int_\Omega \omega(x)\lambda(x) dx}{\int_\Omega\lambda(x) dx}\right) \leq \frac{\int_\Omega\Phi(\omega(x))\lambda(x) dx}{\int_\Omega\lambda(x) dx},
$$
where $\omega$ is any nonnegative function satisfying all the above integrals are meaningful.
\end{lemma}

\begin{proof}[Proof of Theorem \ref{thm:blowup}]
First of all, it is obvious to recognize from Lemma \ref{lem:extension} and \ref{M2} that the function $h$ is non-decreasing and convex with $h(0)=0$ and $h(s)>0$ for $s>0$. Let $s_0>0$ be as in \eqref{eq:germ-introduction}. By $h=h_0$ on $[0,s_0]$ together with \eqref{eq:p-growth-global} and \eqref{eq:h-large-growth}, we get $h(s)\sim s^p\mu(\min\{s,s_0\})$ for $s\geq0$. Since $\min\{\lambda s,s_0\}\leq\min\{s,s_0\}$ for $0\leq\lambda\leq1$, the monotonicity of $\mu$ gives
\begin{equation} \label{eq:test-scaling-h}
h(\lambda s)\lesssim \lambda^p h(s) \quad\text{ for } s\geq0,\quad 0\leq\lambda\leq1.
\end{equation}
$\bullet$ \textbf{Step 1:} We introduce two functions $\eta$ and $\eta^*$ as follows:
$$
\eta\in\mathcal{C}^\infty([0,\infty)), \text{ defined by } \eta(s)=
\begin{cases}
1 & \text{ if } s\in[0,1/2], \\
\text{decreasing } & \text{ if } s\in(1/2,1), \\
0 & \text{ if } s\in[1,\infty),
\end{cases}
$$
and
$$
\eta^*(s)=
\begin{cases}
0 & \text{ if } s\in[0,1/2],\\
\eta(s) & \text{ if } s\in (1/2,\infty).
\end{cases}
$$
Let $k\in\mathbb{N}$ satisfy $k\geq 2p/(p-1)$. For a sufficiently large parameter $R$, we define the cut-off functions given by
$$
\psi_R(t,x)=\eta\left(\frac{t+|x|^2}{R}\right)^k \quad\text{ and }\quad \psi_R^*(t,x)=\eta^*\left(\frac{t+|x|^2}{R}\right)^k.
$$
By setting
$$
Q_R:= (0,R)\times B_{\sqrt R} \quad \text{ and } \quad Q_R^*:= \{(t,x)\in Q_R:R/2<t+|x|^2<R\},
$$
where $B_r=\{x\in\mathbb{R}^n:|x|<r\}$, a direct computation gives
$$
\begin{aligned}
\partial_t\psi_R(t,x)=&\frac{1}{R}(\eta^k)'\left(\frac{t+|x|^2}{R}\right),\\
\partial_t^2\psi_R(t,x)=&\frac{1}{R^2}(\eta^k)''\left(\frac{t+|x|^2}{R}\right),\\
\Delta\psi_R(t,x)=&\frac{2n}{R}(\eta^k)'\left(\frac{t+|x|^2}{R}\right)+\frac{4|x|^2}{R^2}(\eta^k)''\left(\frac{t+|x|^2}{R}\right).
\end{aligned}
$$
Since $0\leq\eta\leq1$ and $\eta'$, $\eta''$ are bounded on $[0,\infty)$, there exists $C>0$ such that for each $(t,x)\in\operatorname{supp}\psi_R$ it holds
$$
\left|(\eta^k)'\left(\frac{t+|x|^2}{R}\right)\right|+\left|(\eta^k)''\left(\frac{t+|x|^2}{R}\right)\right| \lesssim \left(\eta^*\left(\frac{t+|x|^2}{R}\right)\right)^{k-2}.
$$
By $|x|^2\leq R$ for $(t,x)\in Q_R$, we obtain
\begin{equation} \label{eq:test-damped-wave-adjoint}
\left|\partial_t^2\psi_R(t,x)-\Delta\psi_R(t,x)-\partial_t\psi_R(t,x)\right| \lesssim R^{-1}\left(\psi_R^*(t,x)\right)^{(k-2)/k}.
\end{equation}
Let us suppose that $u$ is a global energy solution to \eqref{eq:main} in sense of Definition \ref{def:energy} with non-negative initial data $u_0,u_1$. From the fact $p<p_m\leq1+4/n$, we have $H^1\hookrightarrow L^{\max\{2,p\}}$. By \eqref{eq:p-growth-global}, it follows that $h(|u|)\in L^1(Q_R)$. Defining
$$
I_R:= \int_{Q_R}h(|u(t,x)|)\psi_R(t,x) dx dt
$$
and then performing integration by parts in \eqref{eq:energy-formulation}, we arrive at
$$
\begin{aligned}
I_R=&-\int_{\mathbb{R}^n}(u_0+u_1)(x)\psi_R(0,x) dx+\int_{\mathbb{R}^n}u_0(x)\partial_t\psi_R(0,x) dx\\
&+\int_{Q_R}u(t,x)(\partial_t^2\psi_R-\Delta\psi_R-\partial_t\psi_R)(t,x) dx dt.
\end{aligned}
$$
Since $\partial_t\psi_R(0,x)\leq0$ and $u_0\geq0$, it entails from \eqref{eq:test-damped-wave-adjoint} that
\begin{equation} \label{eq:test-damped-wave-integral}
I_R+\int_{\mathbb{R}^n}(u_0+u_1)(x)\psi_R(0,x) dx\leq\frac{C}{R}\int_{Q_R^*}|u(t,x)|(\psi_R^*(t,x))^{(k-2)/k} dx dt.
\end{equation}
Next, defining
$$
J_R:= \frac{1}{|Q_R^*|}\int_{Q_R^*}|u(t,x)|(\psi_R^*(t,x))^{(k-2)/k} dx dt
$$
we apply Lemma \ref{lem:jensen} with $\Omega=Q_R^*$, $\lambda\equiv1$, $\Phi=\mathcal{N}_\mu$ and $\omega(t,x)=|u(t,x)|(\psi_R^*(t,x))^{(k-2)/k}$ to achieve
$$
|Q_R^*|h(J_R)\leq\int_{Q_R^*} h\left(|u(t,x)|(\psi_R^*(t,x))^{(k-2)/k}\right) dx dt.
$$
Using \eqref{eq:test-scaling-h} and $(k-2)/k\geq 1/p$, one has
$$
|Q_R^*|h(J_R)\leq C\int_{Q_R^*}h(|u(t,x)|)\psi_R^*(t,x) dx dt\leq C I_R.
$$
Combining this with \eqref{eq:test-damped-wave-integral} we arrive at
$$
\int_{\mathbb{R}^n}(u_0+u_1)(x)\psi_R(0,x) dx\leq |Q_R^*|\left(\frac{C}{R}J_R-\tilde{C} h(J_R)\right)
$$
with $\tilde{C}>0$. Since $h$ is convex and $h(0)=0$, we have $h(J_R)\geq J_Rh(a)/a$ for $J_R\geq a>0$. Thus, for $0<a\leq s_0$ such that
\begin{equation} \label{eq:test-initial-mass-condition}
\frac{Rh(a)}{a}\geq \frac{C}{\tilde{C}}=:C_0,
\end{equation}
it holds
$$
\frac{C}{R}J_R- \tilde{C} h(J_R)\leq
\begin{cases}
0 & \text{ if } J_R\geq a,\\
Ca/R & \text{ if } J_R<a.
\end{cases}
$$
Taking account of $|Q_R^*|\leq |B_1|R^{1+n/2}$ one finds
\begin{equation} \label{eq:test-initial-mass-bound}
\int_{\mathbb{R}^n}(u_0+u_1)(x)\psi_R(0,x) dx\leq C_1 a R^{n/2}
\end{equation}
for all sufficiently large $R$ and any $a \in (0, s_0]$ satisfying \eqref{eq:test-initial-mass-condition}, where $C_1>0$ independent of $a$, $R$, $u_0$ and $u_1$. \medskip

\noindent$\bullet$ \textbf{Step 2:} Let us now introduce a radial function $\chi\in\mathcal{C}_0^\infty(\mathbb{R}^n)$ fulfilling
$$
\chi(x)=
\begin{cases}
1 & \text{ if } |x|\leq1,\\
\text{decreasing } & \text{ if } 1<|x|<2,\\
0 & \text{ if } |x|\geq2,
\end{cases}
\quad\text{ and }\quad \chi_r=\chi_r(x):= \chi\left(\frac{x}{r}\right)
$$
for a sufficiently large value $r$. By the change of variables $x=ry$, we have $\widehat{\chi_r}(\xi)=r^n\widehat{\chi}(r\xi)$. Hence, for $s\geq0$ it holds
$$
\widehat{(1-\Delta)^{s/2}\chi_r}(\xi)=r^n(1+|\xi|^2)^{s/2}\widehat{\chi}(r\xi).
$$
Taking the inverse Fourier transform and carrying out the change of variables $\zeta=r\xi$, we may arrive at
\begin{equation} \label{eq:test-cutoff-rescaling}
(1-\Delta)^{s/2}\chi_r(x)=\big[(1-r^{-2}\Delta)^{s/2}\chi\big](x/r).
\end{equation}
For any multi-index $\gamma\in\mathbb{N}_0^n$, observing that
$$
\left|\partial_\xi^\gamma(1+r^{-2}|\xi|^2)^{s/2}\right| \lesssim r^{-|\gamma|}(1+r^{-2}|\xi|^2)^{(s-|\gamma|)/2} \lesssim (1+|\xi|^2)^{s/2}
$$
we apply the inverse Fourier transform to obtain
$$
\|(1-r^{-2}\Delta)^{s/2}\chi\|_{L^q}\lesssim1 \quad\text{ with }1<q<\infty.
$$
Again, using the change of variables $x=ry$ it follows from \eqref{eq:test-cutoff-rescaling} that
$$
\|\chi_r\|_{H_q^s}=r^{n/q}\|(1-r^{-2}\Delta)^{s/2}\chi\|_{L^q}\lesssim r^{n/q}.
$$
Therefore, taking account of \eqref{eq:data-space} we claim the following estimate for all sufficiently large $r$:
\begin{equation} \label{eq:test-profile-norm}
\|(\chi_r,\chi_r)\|_{\mathcal{D}^{\alpha}_{m}}\leq C r^{n/m}.
\end{equation}
Choosing $R=r^2$, one finds that the change of variables $x=ry$ leads to
$$
\int_{\mathbb{R}^n}\chi_r(x)\psi_R(0,x) dx=r^n\int_{\mathbb{R}^n}\chi(y)\eta(|y|^2)^k dy.
$$
Since $\chi(y)\eta(|y|^2)^k=1$ on $B_{1/\sqrt{2}}$, we can fix $K>0$ such that
\begin{equation} \label{eq:test-choice-K}
2K\int_{\mathbb{R}^n}\chi(y)\eta(|y|^2)^k dy>C_1,
\end{equation}
where $C_1$ is defined as in \eqref{eq:test-initial-mass-bound}. Let us divide our consideration into two claims as follows:
\begin{itemize}
    \item\textit{Claim 1:} For the first assertion, let $\varepsilon>0$. We choose $b \in (0, s_0)$ such that $CKb\leq\varepsilon$. For $a\in(0,b)$, we put $r=(b/a)^{m/n}$ and $R=r^2$. Since $r,R\to\infty$ as $a\to0^+$, by \eqref{eq:infinite-limsup} we may choose $a$ so that $r$ and $R$ are sufficiently large and $b^{p_m-1}\Lambda_\mu(a)\geq C_0$. Then, from the fact that $p_m-1=2m/n$, we obtain
$$
R\frac{h(a)}{a}=b^{p_m-1}\Lambda_\mu(a)\geq C_0.
$$
After taking $u_0=u_1=Ka\chi_r$, we may conclude that $\|(u_0,u_1)\|_{\mathcal{D}^{\alpha}_{m}}\leq CKa r^{n/m}=CKb\leq\varepsilon$ and
$$
\int_{\mathbb{R}^n}(u_0+u_1)(x)\psi_R(0,x) dx=2KaR^{n/2}\int_{\mathbb{R}^n}\chi(y)\eta(|y|^2)^kdy>C_1aR^{n/2},
$$
which is a contradiction to \eqref{eq:test-initial-mass-bound}.
\item\textit{Claim 2:} For the second assertion, we fix $b \in (0, s_0)$ such that $CKb\leq1$. We put $b_j=b/4^j$ for $j\geq1$. For each $j$ and $a_j \in (0, b_j)$, we set $r_j=(b_j/a_j)^{m/n}$ and $R_j=r_j^2$. Since $m>1$, for each fixed $j$ we also have
$$
r_j\to\infty\quad \text{ as }j\to \infty, \quad a_jr_j^n=b_j^m a_j^{1-m}\to\infty \quad \text{ as } a_j\to0^+.
$$
By \eqref{eq:infinite-limsup}, we can choose $a_j$ so that $r_j$ and $R_j$ are sufficiently large fulfilling the following relations:
\begin{equation} \label{eq:test-profile-scales}
2^j a_jr_j^n\geq1\quad\text{ and }\quad b_j^{p_m-1}\Lambda_\mu(a_j)\geq C_0.
\end{equation}
We define $f\equiv g$ by
$$
f(x)=g(x)=K\sum_{j=1}^\infty 2^j a_j\chi_{r_j}(x).
$$
Since $2^j a_j\leq b2^{-j}$, for any multi-index $\alpha\in\mathbb{N}_0^n$ one realizes
$$
\sum_{j=1}^\infty 2^j a_j\|\partial_x^\alpha\chi_{r_j}\|_{L^\infty}\leq b\|\partial_x^\alpha\chi\|_{L^\infty} \sum_{j=1}^\infty 2^{-j}r_j^{-|\alpha|}\leq b\|\partial_x^\alpha\chi\|_{L^\infty},
$$
which follows that $f,g\in\mathcal{C}^\infty$. By using \eqref{eq:test-profile-norm} and $a_jr_j^{n/m}=b_j$, we get
$$
K\sum_{j=1}^\infty 2^j a_j \|(\chi_{r_j},\chi_{r_j})\|_{\mathcal{D}^{\alpha}_{m}} \leq CK\sum_{j=1}^\infty 2^j b_j=CKb\leq1,
$$
which ensures that $(f,g)\in\mathcal{D}^{\alpha}_{m}$ with $\|(f,g)\|_{\mathcal{D}^{\alpha}_{m}}\leq1$. Since $K\sum_{j=1}^N 2^j a_j\chi_{r_j}(x)\to f(x)$ as $N\to\infty$, we apply the monotone convergence theorem and \eqref{eq:test-profile-scales} to obtain
$$
\int_{\mathbb{R}^n}f(x) dx=K\left(\int_{\mathbb{R}^n}\chi(x) dx\right)\sum_{j=1}^\infty 2^j a_jr_j^n=\infty.
$$
Thus, we $f,g\in\mathcal{C}^\infty\setminus L^1$. For $0<\varepsilon\leq1$, we choose $j$ such that $2^j\geq 1/\varepsilon$ and take $(u_0,u_1)=\varepsilon(f,g)$. By \eqref{eq:test-profile-scales}, one has
$$
\frac{R_jh(a_j)}{a_j}=b_j^{p_m-1}\Lambda_\mu(a_j)\geq C_0.
$$
Moreover, we also arrive at
$$
\int_{\mathbb{R}^n}(u_0+u_1)(x)\psi_{R_j}(0,x) dx \geq 2K\varepsilon 2^j a_jR_j^{n/2} \int_{\mathbb{R}^n}\chi(y)\eta(|y|^2)^k dy>C_1a_jR_j^{n/2},
$$
which contradicts \eqref{eq:test-initial-mass-bound} again.
\end{itemize}
Summarizing, the proof of Theorem \ref{thm:blowup} is demonstrated.
\end{proof}

%==========================================================
\section*{Appendix}
The following lemma establishes the equivalence between mild solutions and energy solutions in the energy class.
\begin{lemma}\label{lem:mild-energy}
Let $n\geq1$, $1<m\leq2$, $1<p<p_m$, $T\in(0,\infty]$ and $(u_0,u_1)\in H^1\times L^2$. Assume that \ref{M1} holds, then a function
\begin{equation}\label{eq:energy-regularity}
u\in\mathcal{C}([0,T);H^1)\cap\mathcal{C}^1([0,T);L^2)
\end{equation}
is an energy solution to \eqref{eq:main} on $[0,T)$ in sense of Definition \ref{def:mild} if and only if it is a mild solution to \eqref{eq:main} on $[0,T)$ in sense of Definition \ref{def:energy}.
\end{lemma}

\begin{proof}
Since $1<p<p_m\leq1+4/n$, the Sobolev embedding theorem gives $H^1\hookrightarrow L^{p+1}$. Using \eqref{eq:p-growth-global} together with H\"older's inequality, for any $w_1,w_2\in H^1$ we obtain
$$
\left\lVert\mathcal{N}_\mu(w_1)-\mathcal{N}_\mu(w_2)\right\rVert_{H^{-1}}
\lesssim \bigl(\left\lVert w_1\right\rVert_{H^1}^{p-1}+\left\lVert w_2\right\rVert_{H^1}^{p-1}\bigr)\left\lVert w_1-w_2\right\rVert_{H^1}.
$$
As a consequence, it implies from \eqref{eq:energy-regularity} that $\mathcal{N}_\mu(u)\in\mathcal{C}([0,T);H^{-1})$. From \eqref{eq:D-fourier} and \eqref{eq:L-formula}, applying Plancherel's theorem and the dominated convergence theorem for any $s\in\mathbb{R}$, $f\in H^s$, $j=0,1,2,3$ and $0<T_0<T$, we obtain
\begin{equation}\label{eq:energy-linear-bound}
\left\lVert\partial_t^jD(t)f\right\rVert_{H^{s+1-j}}\leq C_{T_0}\left\lVert f\right\rVert_{H^s} \quad\text{ for } 0\leq t\leq T_0, \quad\text{ and }\quad \partial_t^jD(\cdot)f\in\mathcal{C}([0,T_0];H^{s+1-j}).
\end{equation}
The Fourier representation of $D(t)$ also gives
\begin{equation}\label{eq:linear-D-identities}
\partial_t^2D-\Delta D+\partial_tD=0, \quad D(0)=0, \quad \partial_tD(0)=I, \quad \partial_t^2D(0)=-I.
\end{equation}
By denoting
$$
v(t):=D(t)(u_0+u_1)+\partial_tD(t)u_0+\int_0^tD(t-\tau)\mathcal{N}_\mu(u(\tau))d\tau,
$$
we apply \eqref{eq:energy-linear-bound} together with the dominated convergence theorem to deduce that $v\in\mathcal{C}([0,T);L^2)$. Taking account of $D(0)=0$ and differentiating in $H^{-1}$, it yields
$$
v_t(t)=\partial_tD(t)(u_0+u_1)+\partial_t^2D(t)u_0+\int_0^t\partial_tD(t-\tau)\mathcal{N}_\mu(u(\tau))d\tau.
$$
Together with \eqref{eq:energy-linear-bound}, one claims
\begin{equation}\label{eq:v-regularity}
v\in\mathcal{C}([0,T);L^2)\cap\mathcal{C}^1([0,T);H^{-1}).
\end{equation}
Again, differentiating the expression for $v_t(t)$ in $H^{-2}$ and using \eqref{eq:linear-D-identities} we obtain
\begin{equation}\label{eq:v-equation}
v_{tt}-\Delta v+v_t=\mathcal{N}_\mu(u), \quad v(0)=u_0, \quad v_t(0)=u_1.
\end{equation}
Assume that $u$ is an energy solution and we put $w:=(1-\Delta)^{-1}(u-v)$. By Definition \ref{def:energy} and \eqref{eq:v-equation}, we have
\begin{equation}\label{eq:w-equation}
w_{tt}-\Delta w+w_t=0, \quad w(0)=w_t(0)=0.
\end{equation}
From \eqref{eq:energy-regularity} and \eqref{eq:v-regularity}, we deduce that
$$
w\in\mathcal{C}([0,T);H^2)\cap\mathcal{C}^1([0,T);H^1).
$$
In view of \eqref{eq:w-equation}, we also achieve $w_{tt}=\Delta w-w_t\in\mathcal{C}([0,T);L^2)$. Then, multiplying \eqref{eq:w-equation} by $w_t$ and integrating over $\mathbb{R}^n$ we derive
$$
\frac{1}{2}\frac{d}{dt}\left(\left\lVert w_t(t)\right\rVert_{L^2}^2+\left\lVert\nabla w(t)\right\rVert_{L^2}^2\right)+\left\lVert w_t(t)\right\rVert_{L^2}^2=0.
$$
Integrating this identity over $[0,t]$ and using the vanishing initial data in \eqref{eq:w-equation}, we conclude that $w_t=0$, which implies $w=0$ due to $w(0)=0$. Thus, it follows that $u=v$, i.e. $u$ is a mild solution. \medskip

Conversely, assume that $u$ is a mild solution in sense of Definition \ref{def:mild}. By continuity, the identity $u=v$ holds for all $t\in[0,T)$. Then, from \eqref{eq:v-equation} one obtains \eqref{eq:energy-formulation} required by the corresponding initial conditions. Finally, the embedding $H^1\hookrightarrow L^{p+1}$ together with \eqref{eq:p-growth-global} ensures that $\mathcal{N}_\mu(u)\in L^1_{\mathrm{loc}}((0,T)\times\mathbb{R}^n)$. Therefore, $u$ is an energy solution in the sense of Definition \ref{def:energy}. In this way, our proof is complete.
\end{proof}

\begin{lemma} \label{lem:exp-convolution}
Let $c>0$ and $d\geq0$. Then, the following estimate for $t\geq0$ holds:
$$
\int_0^t \mathrm{e}^{-c(t-\tau)}(1+\tau)^{-d}d\tau\lesssim (1+t)^{-d}.
$$
\end{lemma}

\begin{proof}
For $0\leq t\leq2$, the conclusion is clear. For $t>2$, we may split the integral on $[0,t]$ into $[0,t/2]$ and $[t/2,t]$ to conclude the desired estimate. Hence, our proof is complete.
\end{proof}

\section*{Acknowledgments}
Duc An Phan sincerely acknowledges the financial support provided by the Banking Academy of Vietnam. The research of Tuan Anh Dao is funded by the Vietnam National Foundation for Science and Technology Development (NAFOSTED) under grant number 101.02-2025.23. \medskip

\textbf{Conflict of interest:} The authors declare no conflict of interest. \medskip

\textbf{Data Availability Statement:} Our manuscript has no associated data, and no new data were generated during the study.


\begin{thebibliography}{00}

\bibitem{ChenReissig2024} W. Chen, M. Reissig, On the critical regularity of nonlinearities for semilinear classical wave equations, Math. Ann. \textbf{390} (2024) 4087-4122. \url{https://doi.org/10.1007/s00208-024-02853-5}

\bibitem{EGR2020} M.R. Ebert, G. Girardi, M. Reissig, Critical regularity of nonlinearities in semi-linear classical damped wave equations, Math. Ann. \textbf{378} (2020) 1311-1326. \url{https://doi.org/10.1007/s00208-019-01921-5}

\bibitem{Fujita1966} H. Fujita, On the blowing up of solutions of the Cauchy problem for $u_t=\Delta u+u^{1+\alpha}$, J. Fac. Sci. Univ. Tokyo Sect. I \textbf{13} (1966) 109-124. \url{https://doi.org/10.15083/00039873}

\bibitem{Girardi2025} G. Girardi, Critical non-linearity for some evolution equations with Fujita-type critical exponent, Nonlinear Differ. Equ. Appl. \textbf{32} (2025), Article 3. \url{https://doi.org/10.1007/s00030-024-01012-8}

\bibitem{Grafakos2014} L. Grafakos, Classical Fourier Analysis, third ed., Graduate Texts in Mathematics, vol. 249, Springer, New York, 2014. \url{https://doi.org/10.1007/978-1-4939-1194-3}

\bibitem{HMOZ2011} H. Hajaiej, L. Molinet, T. Ozawa, B. Wang, Necessary and sufficient conditions for the fractional Gagliardo-Nirenberg inequalities and applications to Navier-Stokes and generalized boson equations, in: Harmonic Analysis and Nonlinear Partial Differential Equations, RIMS K\^oky\^uroku Bessatsu B26 (2011) 159-175.

\bibitem{IkehataOhta2002} R. Ikehata, M. Ohta, Critical exponents for semi-linear dissipative wave equations in $\mathbb{R}^N$, J. Math. Anal. Appl. \textbf{269} (2002) 87-97. \url{https://doi.org/10.1016/S0022-247X(02)00021-5}

\bibitem{IIOW2019} M. Ikeda, T. Inui, M. Okamoto, Y. Wakasugi, $L^p$-$L^q$ estimates for the damped wave equation and the critical exponent for the nonlinear problem with slowly decaying data, Commun. Pure Appl. Anal. \textbf{18} (2019) 1967-2008. \url{https://doi.org/10.3934/cpaa.2019090}

\bibitem{IIW2017} M. Ikeda, T. Inui, Y. Wakasugi, The Cauchy problem for the nonlinear damped wave equation with slowly decaying data, NoDEA Nonlinear Differential Equations Appl. \textbf{24} (2017), Art. 10. \url{https://doi.org/10.1007/s00030-017-0434-1}

\bibitem{IkedaWakasugi2015} M. Ikeda, Y. Wakasugi, A note on the lifespan of solutions to the semilinear damped wave equation, Proc. Amer. Math. Soc. \textbf{143} (2015) 163-171. \url{https://doi.org/10.1090/S0002-9939-2014-12201-5}

\bibitem{Matsumura1976} A. Matsumura, On the asymptotic behavior of solutions of semi-linear wave equations, Publ. Res. Inst. Math. Sci. \textbf{12} (1976) 169-189. \url{https://doi.org/10.2977/prims/1195190962}

\bibitem{Narazaki2004} T. Narazaki, $L^p$-$L^q$ estimates for damped wave equations and their applications to semi-linear problem, J. Math. Soc. Japan \textbf{56} (2004) 585-626. \url{https://doi.org/10.2969/jmsj/1191418647}

\bibitem{Nishihara2003} K. Nishihara, $L^p$-$L^q$ estimates of solutions to the damped wave equation in 3-dimensional space and their application, Math. Z. \textbf{244} (2003) 631-649. \url{https://doi.org/10.1007/s00209-003-0516-0}

\bibitem{TangDuong2026} T.L. Tang, D.V. Duong, On the asymptotic profile of solutions to semi-linear damped wave equations with critical nonlinearities, Vietnam J. Math. (2026), published online 30 June 2026. \url{https://doi.org/10.1007/s10013-026-00825-7}

\bibitem{TodorovaYordanov2001} G. Todorova, B. Yordanov, Critical exponent for a nonlinear wave equation with damping, J. Differ. Equ. \textbf{174} (2001) 464-489. \url{https://doi.org/10.1006/jdeq.2000.3933}

\bibitem{Zhang2001} Q.S. Zhang, A blow-up result for a nonlinear wave equation with damping: the critical case, C. R. Acad. Sci. Paris S\'er. I Math. \textbf{333} (2001) 109-114. \url{https://doi.org/10.1016/S0764-4442(01)01999-1}

\end{thebibliography}
\end{document}